\documentclass[11pt]{article}

\usepackage{amsmath, amsthm, amssymb}
\usepackage{xcolor}
\usepackage{tikz}
\usepackage{graphicx}
\usepackage{float}
\usepackage{enumitem}
\usetikzlibrary{positioning,arrows.meta}

\usepackage[ruled,vlined]{algorithm2e}
\usepackage{hyperref}

\usepackage{graphicx}      
\usepackage{subcaption}     
\usepackage{tikz}          
\usetikzlibrary{arrows.meta} 
\newtheorem{theorem}{Theorem}[section]
\newtheorem{lemma}[theorem]{Lemma}
\newtheorem{claim}[theorem]{Claim}
\newtheorem{proposition}[theorem]{Proposition}
\theoremstyle{definition}
\newtheorem{definition}[theorem]{Definition}

\newtheorem{corollary}[theorem]{Corollary}
\newtheorem*{corollary*}{Corollary}
\newtheorem*{lemma*}{Lemma}

\newtheorem{observation}[theorem]{Observation}

\newtheorem{algstatement}{Algorithm}
\newcommand{\BA}{\begin{algstatement}\normalfont}
\newcommand{\EA}{\end{algstatement}}

\newcommand{\CP}{\mathrm{CP}}   
\newcommand{\OPT}{\mathrm{OPT}} 

\usepackage{xcolor}
\newcommand{\chg}[1]{{\color{red}#1}}

\title{Cyclic-Colors Tower of Hanoi}
\author{%
  Romi Breuer\thanks{Blavatnik School of Computer Science and AI,
    School of Mathematical Sciences, Tel Aviv University,
    Tel Aviv, Israel. Email: \texttt{romibreuer@mail.tau.ac.il}.
    Part of this research was conducted while the first author
    had no institutional affiliation.}
  \and
  Mira Gonen\thanks{School of Computer Science, Ariel University,
    Ariel, 40700, Israel. Email: \texttt{mirag@ariel.ac.il}.}%
}
\date{}

\begin{document}

\maketitle

\begin{abstract}
We introduce the \emph{Cyclic-Colors Tower of Hanoi}, a three-color
generalization of the Magnetic Tower of Hanoi.
In addition to the classical Tower of Hanoi rules,
each disk has a
color in $\mathbb{Z}_3$, which increases by one modulo three
whenever the disk is moved, and a disk may be placed on a nonempty peg
only if its new color matches that of the disks on the peg.
The goal is to transfer a tower of $n$ disks with a common
initial color from a source peg to a different target peg in
the fewest moves, ending with a prescribed common final color.

Our main contribution is a set of explicit bounds on the optimal number
of moves for every choice of initial and final colors. We construct
recursive algorithms, determine their exact move counts, and prove
lower bounds.
Together, these results bound the ratio
between the algorithmic and optimal move counts.
Depending on whether the difference between the final color and the initial color is $0,1$ or $2$, the limit superior of this ratio as $n$ tends to infinity
is at most $\frac{3+\sqrt{3}}{2}$, $1+\sqrt{3}$, and
$2$, respectively.
Consequently, the bounds are tight up to a constant factor, and the optimal
number of moves is $\Theta((1+\sqrt{3})^n)$ in all three
cases.

The recursive algorithms and the lower bounds use auxiliary
instances in which some pegs
have prescribed colors: a disk can be placed on a constrained peg only if its
new color matches the peg's prescribed
color. We establish an exact correspondence between
fully constrained instances and the directed
cyclic Tower of Hanoi.
When the difference between the final color and the initial color is $2$, we further show that the ratio of our algorithm's
move count to the optimal move count of the corresponding
fully constrained instance converges to $4-2\sqrt{3}$.
\end{abstract}


\section{Introduction}

For more than a century, the Tower of Hanoi (ToH) puzzle has been a source of fundamental recursive problems in mathematics and theoretical computer science~\cite{hinz2018}. In the classical three-peg puzzle, $n$ disks of distinct sizes must be transferred from a source peg to a target peg, one disk at a time, without ever placing a larger disk on a smaller one. The optimal number of moves is $2^n-1$. Many variants arise by imposing additional restrictions on legal moves.
Of particular relevance here are the Magnetic Tower of Hanoi and the directed cyclic Tower of Hanoi described below.

The principal conceptual predecessor of the model studied in this paper is the Magnetic Tower of Hanoi (MToH) introduced by Levy~\cite{levy2010}. Each disk has a magnetic orientation, which can be seen as two distinct colored sides (e.g., Red and Blue).
The rules are the same as those of the classical puzzle, with the additional constraints that each disk is flipped when moved and that two disks may not be stacked if their touching sides share the same color. The underlying algorithms and the exact number of required moves depend fundamentally on whether the puzzle's pegs are 
constrained to
prescribed colors, or free (unconstrained).
In the \emph{Colored MToH} variant, the pegs have fixed
colors, and an empty peg accepts a disk only when its
bottom face has the color opposite to the peg's prescribed color. In the \emph{Free MToH}
variant, all pegs are unconstrained, and an empty peg
accepts either orientation. Its optimal algorithm uses
auxiliary instances with different combinations of
constrained and unconstrained pegs, reducing the move
count while retaining $\Theta(3^n)$
growth~\cite{levy2010optimal}.

To explain the connection with our model,
we represent each disk in MToH by the color of its upper
face, encoded as $0$ or $1$. Flipping a disk when it is moved increments this recorded color by one modulo $2$.
In other words, the magnetic color evolution is the two-color cycle
$
0\longrightarrow1\longrightarrow0$.
Since, in the original description, the two faces of each disk have opposite colors,
the requirement that touching faces have different colors is
equivalent to requiring that the two disks' colors agree.
Thus a disk may be placed on another disk only when their
recorded colors agree.

Our model generalizes the magnetic color mechanism from two colors to three cyclically ordered colors. Each disk has a color in $\mathbb Z_3=\{0,1,2\}$, and whenever a disk is moved its color is incremented by one modulo $3$:
\[
0\longrightarrow1\longrightarrow2\longrightarrow0.
\]
A disk may be placed on another disk only when their colors agree.
The goal is to transfer a monochromatic tower between distinct source
and target pegs, starting with a prescribed common initial color and
ending with a prescribed common final color, using the fewest moves.
 In addition to the basic Cyclic-Colors problem, in which all three pegs are unconstrained, we introduce auxiliary \emph{Constrained Cyclic-Colors} instances. A peg may be 
constrained to
a prescribed color $0$, $1$, or $2$, or may be unconstrained (free), denoted by $\mathtt{N}$. When a constrained peg is empty, only a disk of the peg's prescribed color may be placed on it; an unconstrained peg has no such restriction. Note that the notation $\mathtt{N}$ and the use of mixtures of constrained and free pegs are direct analogues of the free/colored-peg distinction in MToH.
Such instances arise naturally in recursive solutions: a disk that
remains fixed on a peg requires every smaller disk placed above it
to have the same color.


Another important variant related to our work is the directed cyclic Tower of Hanoi (directed cyclic ToH), in which the three pegs are arranged in a directed cycle and disks may move only in the prescribed cyclic direction~\cite{atkinson1981}. Atkinson showed that the optimal number of moves is governed by recurrences whose characteristic growth rate is $1+\sqrt3$; in particular, the relevant transfer costs are $\Theta((1+\sqrt3)^n)$~\cite{atkinson1981}.
Er~\cite{er1984} 
subsequently gave an iterative algorithm
for the same problem, generating the moves without
recursive calls.
When the three pegs are constrained to three colors in the appropriate cyclic order, the rule that every moved disk changes color by $+1\pmod3$ forces legal transfers between constrained pegs to follow a directed cycle. We prove that the corresponding Constrained Cyclic-Colors instances have exactly the same optimal costs as the appropriate directed cyclic ToH problems. These instances therefore provide basic subproblems with known $\Theta((1+\sqrt3)^n)$ cost and serve as building blocks for both the upper- and lower-bound arguments.



Other variants of the Tower of Hanoi puzzle change the number of pegs or the permitted disk operations.
The four-peg Tower of Hanoi, also known as Reve's puzzle, retains the classical stacking rule while providing an additional auxiliary peg;
Bousch~\cite{bousch2014} proved the optimality of the
Frame--Stewart algorithm~\cite{frame1941,stewart1941,klavzar2002} for this variant.
In Stockmeyer's four-peg star variant, transfers are permitted only between a central peg and one of three exterior pegs;
Bousch~\cite{bousch2017stockmeyer} established the optimal move count.
A different modification is the disk-exchange variant studied by Stockmeyer et al.~\cite{stockmeyer1995exchanging} (see also Scorer et al.~\cite{scorer1944}),
in which the smallest disk may move freely, while every other permitted operation exchanges two disks of consecutive sizes that are topmost on different pegs.

Related recursive phenomena occur in other constained Hanoi variants. 
Berend et al.~\cite{berend2012} study the $\mathrm{Path}_h$ problem, in which disks may move only between neighboring pegs on a path, and identify sets of mutually recursive transfer tasks. Minsker's Cyclic Towers of Antwerpen variants~\cite{minsker2014} combine cyclic move restrictions with several interacting tower transfers; exact optimality is established for one variant, while it remains open for the others. More recently, Hinz et al.~\cite{hinz2022dudeney} studied graph-restricted Hanoi transfer problems and the associated minimum move counts. These works, together with MToH, show that interdependent auxiliary tasks are a recurring feature of constrained Hanoi systems. 


We introduce a three-color generalization of MToH and establish
explicit finite bounds on its optimal move counts through recursive
constructions and lower-bound arguments. The exponential growth rate
and asymptotic approximation guarantees follow as consequences.

\subsection{Our Main Contributions}

For the statements below, let $n$ denote the number of disks
and let $c\in\mathbb{Z}_3$ denote their common initial color.
All color arithmetic is modulo three, and all transfers
are between distinct source and target pegs.
Write $C_{\mathtt{NNN}}(n,c,c')$ for the minimum number of
moves required to transfer the tower from initial color $c$
to final color $c'$ when all three pegs are unconstrained.
Write $A_{\mathtt{NNN}}(n,c,c')$ for the number of moves
used by our recursive algorithm for the same instance.
Finally, $C_{\mathtt{012}}(n,0,2)$ denotes the minimum
number of moves for the corresponding instance when the
source, auxiliary, and target pegs have prescribed colors
$0$, $1$, and $2$, respectively.

Our main result gives explicit upper and lower bounds on the
optimal number of moves in the unconstrained Cyclic-Colors
Tower of Hanoi.
For every $n\ge3$ and $c\in\mathbb Z_3$,
\begin{align*}
x_n+7
 &\le C_{\mathtt{NNN}}(n,c,c)\le2x_n+x_{n-1}+1,\\
x_n+5
 &\le C_{\mathtt{NNN}}(n,c,c+1)\le x_{n+1}-1,\\
 x_n+6
 &\le C_{\mathtt{NNN}}(n,c,c+2)\le2x_n+3,
\end{align*}
where $ x_n=\frac{(1+\sqrt3)^n-(1-\sqrt3)^n}{2\sqrt3}$.
The upper bounds are the exact move counts of our recursive algorithms.
These explicit inequalities imply, for $r\in\{0,1,2\}$,
\[
 C_{\mathtt{NNN}}(n,c,c+r)=\Theta((1+\sqrt3)^n),
\]
and give asymptotic approximation guarantees of $(3+\sqrt3)/2$ for $r=0$, $1+\sqrt3$
for $r=1$ and $2$ for $r=2$
(Theorem~\ref{cor:approximation-guarantee} and
Corollary~\ref{cor:unrestricted-asymptotics}).
These approximation guarantees bound the limit superior
of $A_{\mathtt{NNN}}(n,c,c+r)/C_{\mathtt{NNN}}(n,c,c+r)$
for $r\in\{0,1,2\}$, comparing each algorithm with the optimum
for the same unconstrained instance.
Exact optimality of the constructed unconstrained algorithms
remains open.

In addition, we compare the algorithmic costs with the optimal
costs of the corresponding fully constrained instances for $r\neq 0$.
For initial color $0$ and final color $1$, the costs agree.
For initial color $0$ and final color $2$, we prove
\[
 \lim_{n\to\infty}
 \frac{A_{\mathtt{NNN}}(n,0,2)}
      {C_{\mathtt{012}}(n,0,2)}
 =4-2\sqrt3.
\]
Thus the construction for $r=2$ uses asymptotically about
$46.4\%$ fewer moves than the optimal solution of the
corresponding fully constrained instance.

We proceed as follows. Section~\ref{sec:model} gives the model, structural properties,
and correspondence with directed cyclic ToH.
Section~\ref{sec:ub} first derives the immediate upper bounds
from the fully constrained instances, then develops the
recursive algorithms, solves their recurrences, and compares
their costs with the optimal costs of the corresponding
fully constrained instances.
Section~\ref{sec:lb} proves the explicit lower bounds and
combines them with the algorithmic upper bounds to establish
the main result and its asymptotic consequences.
Section~\ref{sec:conclusion} discusses computational evidence
and open problems.

\section{Problem Formulation and Preliminaries}
\label{sec:model}
\subsection{Cyclic-Colors Tower of Hanoi}
The Cyclic-Colors ToH problem studied in this work is the following. We are given a
four-tuple $(D,P,\mathbb{Z}_3,\mathcal{R})$, where
\begin{itemize}
  \item $D=\{d_1,d_2,\dots,d_n\}$ is a set of $n$ distinct disks,
        totally ordered by size: $d_1<d_2<\cdots<d_n$;
  \item $P=\{p_1,p_2,p_3\}$ is a set of $3$ distinct pegs;
  \item $\mathbb{Z}_3=\{0,1,2\}$ is the set of $3$ colors
        (all color arithmetic is modulo $3$);
  \item $\mathcal{R}$ is the set of rules governing legal transitions, which always includes the following four base rules:
\begin{enumerate}
  \item\label{item:1r} Only one disk may be moved at a time.
  \item\label{item:2r} A larger disk may not be placed on top of a smaller disk.
  \item\label{item:3r} A disk may only be placed on top of a disk of the same color (after the move), or onto
        an empty peg.
      
  \item\label{item:4r} When a disk is moved its color is incremented by $+1\pmod{3}$.
\end{enumerate}
\end{itemize}

\begin{definition}[Colored state]\label{def:state}
A \emph{colored state} is a function $s:D\to \mathbb{Z}_3\times P$, where
$s(d)=(s_C(d),s_P(d))$ records the color and peg of each disk $d$.
A colored state is \emph{valid} if, for every peg $p\in P$, the disks
on $p$ are totally ordered by size with the smallest on top and have the same color; i.e., if
$s_P(d_i)=s_P(d_j)=p$ and $i<j$ then $d_i$ sits on top of $d_j$ on $p$, and $s_C(d_i)=s_C(d_j)$ for any $d_i,d_j$ with $s_P(d_i)=s_P(d_j)$.
\end{definition}

For a valid state $s$ and a peg $p$, the disks on $p$ form a \emph{tower on $p$}; its
\emph{color} is the common color of its disks. In particular, a set of disks
all lying on one peg forms a tower.

\begin{definition}[Move]\label{def:move}
A \emph{move} of disk $d\in D$ is a triple $(d,p',c')$ specifying a
destination peg $p'\in P$, and a 
color $c'\in\mathbb{Z}_3$. Applying
$(d,p',c')$ to state $s$ yields state $s'$ defined by
\[
  s'(d_i) =
  \begin{cases}
    (c',\,p') & \text{if }d_i=d,\\
    s(d_i)    & \text{otherwise.}
  \end{cases}
\]
A move is \emph{legal} in state $s$ if $d$ is the topmost disk on its current peg,
$p'\neq s_P(d)$, the resulting state $s'$ is valid, 
and all conditions
in $\mathcal{R}$ are satisfied.
Although $c'$ is recorded as part of the move, it is uniquely determined by the
current color through base rule~\ref{item:4r}.
\end{definition}

\begin{definition}[Solution sequence and  cost]\label{def:sol}
A \emph{solution sequence of length $m$} from colored state $s_0$ to
colored state $s^*$ is a sequence of colored states
\[
  \mathcal{S}=(s_0,s_1,\ldots,s_m)
\]
such that, for every $1\le t\le m$, there is a legal move
  $(d^{(t)},p^{(t)},c'^{(t)})$
in state $s_{t-1}$ whose application yields $s_t$, and
$ s_m=s^*$.
Equivalently, we may write
\[
s_0
\xrightarrow{(d^{(1)},p^{(1)},c'^{(1)})}
s_1
\xrightarrow{(d^{(2)},p^{(2)},c'^{(2)})}
\cdots
\xrightarrow{(d^{(m)},p^{(m)},c'^{(m)})}
s_m.
\]
The \emph{cost} of $\mathcal{S}$ is $m=|\mathcal{S}|-1$. The
\emph{optimal cost} is
\[
  \OPT(s_0,s^*)
  =\min\bigl\{|\mathcal{S}|-1:\mathcal{S}\text{ is a solution sequence
   from }s_0\text{ to }s^*\bigr\},
\]
with $\OPT(s_0,s^*)=\infty$ if no solution sequence exists. Computing
$\OPT(s_0,s^*)$ is equivalent to finding the shortest path from $s_0$
to $s^*$ in the directed \emph{state graph}, whose vertices are all
valid colored states and whose edges are legal moves.
\end{definition}

We fix $s_\mathrm{src}$ as the state with all disks on peg $p_s$ with
color $c$, and $s_\mathrm{tgt}$ as the state with all disks on peg
$p_t$ with color $c'$; we require $p_s\ne p_t$, including when $c=c'$; we write $p_a$ for the remaining peg,
$\{p_a\}=P\setminus\{p_s,p_t\}$, and refer to it as the \emph{auxiliary
peg}. The objective is to determine or bound $\OPT(s_\mathrm{src},s_\mathrm{tgt})$.

To study the Cyclic-Colors ToH problem, we consider several variants of the problem 
in which each peg may additionally be constrained to a prescribed color 
in
$\mathbb{Z}_3$; the colors of the pegs do not change during the solution
sequence.

\begin{definition}[Constrained Cyclic-Colors ToH]\label{def:cc-colored-pegs}
Each peg $p$ is either assigned a peg constraint $\gamma_p\in\mathbb{Z}_3$, or is unconstrained so $\gamma_p= \mathtt{N}$, where
$\mathtt{N}$ denotes a peg with no color constraint. In
particular, $\mathtt{N}\notin\mathbb{Z}_3$ and is not a color. In addition to the four base
rules above, a disk $d$ may be placed onto an empty peg $p$ only if either
$\gamma_p=\mathtt{N}$ or its new color equals the peg's color, namely, $s'_{C}(d)=\gamma_p$.

For source, auxiliary, and target pegs $p_s,p_a,p_t$, respectively, write
\[
  \gamma=(\gamma_s,\gamma_a,\gamma_t)\in(\mathbb{Z}_3\cup\{\mathtt{N}\})^3
\]
for their \emph{peg-color pattern}. For concrete patterns we use the compact word notation
$\gamma_s\gamma_a\gamma_t$; for example,
$\mathtt{N12}$ denotes the tuple $(\mathtt{N},1,2)$.

For $n\ge 1$, a peg-color pattern $\gamma$, distinct source and target pegs
$p_s,p_t\in P$, and disk colors $c,c'\in\mathbb Z_3$, we call
$\mathcal I=(n,\gamma,p_s,p_t,c,c')$
a \emph{constrained-peg problem instance}, or simply the
$(n,\gamma,p_s,p_t,c,c')$-problem. We call an instance \emph{fully constrained} if $\gamma\in\mathbb{Z}_3^3$, that is,
if none of its pegs is unconstrained. The auxiliary peg is the unique peg in
$P\setminus\{p_s,p_t\}$, and the entries of $\gamma$ are always ordered as
(source, auxiliary, target).
Notice that the unconstrained problem is the $(n,\mathtt{NNN},p_s,p_t,c,c')$-problem.

The instance $\mathcal I=(n,\gamma,p_s,p_t,c,c')$ is
\emph{endpoint-compatible} if
$  \gamma_s\in\{\mathtt{N},c\}$
  and $ \gamma_t\in\{\mathtt{N},c'\}$.
If $\mathcal I$ is endpoint-compatible, define
$
  C_{\gamma}(n,p_s,p_t,c,c')=\OPT(s_\mathrm{src},s_\mathrm{tgt})$;
otherwise set $C_{\gamma}(n,p_s,p_t,c,c')=\infty$. Thus
$C_{\gamma}(n,p_s,p_t,c,c')$ is the optimal cost of the
$(n,\gamma,p_s,p_t,c,c')$-problem.

When $p_s=p_1$ and $p_t=p_3$, we  abbreviate
$(n,\gamma,c,c'):=(n,\gamma,p_1,p_3,c,c')$
and $C_{\mathtt{NNN}}(n,c,c'):=C_{\mathtt{NNN}}(n,p_1,p_3,c,c')$.
\end{definition}

\subsection{Basic Properties}

\begin{observation}\label{lem:peg-monochromatic}
In every colored state occurring in a solution sequence of an
$(n,\gamma,p_s,p_t,c,c')$-problem, every nonempty peg is monochromatic:
all disks occupying that peg have the same color.
\end{observation}
\begin{proof}
The initial state $s_{\mathrm{src}}$ is valid, and every legal move
yields a valid state (Definition~\ref{def:move}). By Definition~\ref{def:state},
in a valid state all disks on a peg have the same color.
\end{proof}

\begin{observation}\label{obs:invariant}
In every colored state occurring in a solution sequence of an endpoint-compatible $(n,\gamma,p_s,p_t,c,c')$-problem,
every disk on a constrained peg $p$ has color
exactly $\gamma_p$.
\end{observation}
\begin{proof}
We prove the assertion by induction on the state index
in the solution sequence $(s_0,\ldots,s_m)$.
The assertion holds for $s_0$: if the constrained peg is the source peg, endpoint
compatibility gives $\gamma_s=c$, and every other constrained peg is empty. 
Suppose the assertion holds in $s_i$, and consider the
legal move from $s_i$ to $s_{i+1}$.
If a disk is moved onto an empty constrained peg $p$, the
additional peg constraint requires its new color to be $\gamma_p$. If $p$ is nonempty,
Observation~\ref{lem:peg-monochromatic} and base rule~\ref{item:3r} require the arriving disk to
match the color already present on $p$, which by the induction hypothesis is $\gamma_p$.
Thus the assertion is preserved  in $s_{i+1}$.
\end{proof}


\begin{lemma}\label{lem:rec}
Consider any legal solution sequence on $n\ge 2$ disks. Immediately before
any move of the largest disk $d_n$, all $n-1$ smaller disks form a tower
on a single peg different from the peg containing $d_n$.
More precisely, if $d_n$ is about to move from a  peg $p$ to a
distinct peg $p'$, then all $n-1$ smaller disks are positioned on
the unique remaining peg
$q$, where $\{q\}=P\setminus\{p,p'\}$.
Thus every move of $d_n$ uniquely determines the source, target, and
auxiliary roles of the three pegs.
\end{lemma}

\begin{proof}
Consider any move of $d_n$ from a peg $p$ to a distinct 
peg $p'$. Immediately before this move, no smaller disk can be on $p$,
since otherwise $d_n$ would not be topmost
and could not be moved.
Likewise, no smaller disk can be on $p'$, since $d_n$ cannot be placed
on top of a smaller disk. Since there are exactly three pegs, all
$n-1$ smaller disks must therefore be on the unique third peg
$q$, where $\{q\}=P\setminus\{p,p'\}$.
Because base rule~\ref{item:2r} 
forces these disks to be ordered by size, they form
a tower on $q$. 
\end{proof}

\begin{lemma}\label{lem:induced-peg-color}
Consider a consecutive segment of a solution sequence
during which the largest disk $d_n$ remains fixed on a peg $p$
with color $c$. With respect to the moves of the $n-1$ smaller
disks during this segment, the peg $p$ behaves
exactly as a peg constrained to color $c$:
a move of a smaller disk onto $p$ that satisfies
the other rules satisfies the color-matching rule if and only
if the disk's color after the move is $c$,
and whenever smaller disks occupy $p$, they all have color $c$. The constraints of the other two pegs are unchanged.
\end{lemma}

\begin{proof}
Since $d_n$ is the largest disk, its presence at the bottom
of $p$ creates no size obstruction for the smaller disks.

By Observation~\ref{lem:peg-monochromatic}, all disks
stacked above $d_n$ have the same color $c$.
If no smaller disk occupies $p$,
a disk placed there lands directly on $d_n$. Otherwise,
it lands on the topmost smaller disk, which also has
color $c$, and must satisfy the size rule. In either case,
an otherwise legal move onto $p$ satisfies
base rule~\ref{item:3r} exactly when the moved disk's
new color is $c$.

Removing the fixed disk $d_n$ therefore leaves an induced
$(n-1)$-disk problem in which $p$ is constrained to color $c$:
when $p$ is empty in the induced problem, its fixed color
imposes the same restriction as $d_n$; when it is nonempty,
its topmost disk imposes that restriction.
\end{proof}





Next we record two symmetries used in the recursive
subproblems of Sections~\ref{sec:ub} and~\ref{sec:lb}:
\emph{peg relabeling}, which changes the peg labels while
preserving their source, auxiliary, and target roles,
and \emph{color normalization}, which subtracts the initial
color modulo three from every disk color and every fixed
peg color, leaving unconstrained pegs unchanged.
The latter makes the initial disk color $0$.

\begin{lemma}\label{lem:CCeq1}

For any $n\ge1$, any $c,c'\in\mathbb Z_3$, any two distinct physical pegs $p_i,p_j$, and any peg-color pattern $\gamma$, 
any legal solution for the 
$(n,\gamma,p_1,p_3,c,c')$-problem yields a legal solution for the 
$(n,\gamma,p_i,p_j,c,c')$-problem of the same length, and vice versa. Moreover,

\[
 C_{\gamma}(n,p_1,p_3,c,c')
 =C_{\gamma}(n,p_i,p_j,c,c'),
\]
where in each expression the three entries of $\gamma$ refer, in order, to the source,
auxiliary, and target roles.

\end{lemma}
\begin{proof}
Let $p_a$ be the third peg distinct from $p_i,p_j$, and let $\pi$ be the permutation of
physical pegs defined by
$\pi(p_1)=p_i$, $\pi(p_2)=p_a$, and $\pi(p_3)=p_j$.
Given a solution sequence $\mathcal S$ to the $(n,\gamma,p_1,p_3,c,c')$-problem, replace every occurrence of a physical peg $p$ by
$\pi(p)$, while leaving disk identities and disk colors unchanged. Let $\mathcal S'$ be the resulting sequence. Base rules~\ref{item:2r} and~\ref{item:4r} 
are unaffected. 
A source, auxiliary, or target peg in the original
sequence is mapped to the source, auxiliary, or target peg, respectively, in the relabeled
sequence $\mathcal S'$, and therefore 
retains the same corresponding constraints. 
Hence the fixed-peg constraints and 
base rule~\ref{item:3r}
are preserved as well. Therefore, $\mathcal S'$ is a solution sequence for the $(n,\gamma,p_i,p_j,c,c')$-problem.  Applying the inverse relabeling permutation $\pi^{-1}$ gives the opposite direction. Thus the relabeling gives a cost-preserving bijection between
solution sequences of the two instances.
\end{proof}

By Lemma~\ref{lem:CCeq1}, the 
optimal cost depends only on the ordered peg-color pattern relative
to the source, auxiliary, and target roles, and not on the identities of the physical pegs.
Hence, whenever the physical source and target pegs are immaterial, we write
$C_{\gamma}(n,c,c'):=C_{\gamma}(n,p_1,p_3,c,c')$, which by Lemma~\ref{lem:CCeq1} equals $C_{\gamma}(n,p_s,p_t,c,c')$ for all distinct pegs $p_s,p_t$.


\begin{lemma}\label{lem:pegsCCeq2}
Let $n\ge1$, let $c,c'\in\mathbb Z_3$, and let
$\gamma=(\gamma_s,\gamma_a,\gamma_t)$ be endpoint-compatible with $(c,c')$. 
Define $\phi_c:\mathbb Z_3\cup\{\mathtt N\}
\to\mathbb Z_3\cup\{\mathtt N\}$ by
\[
\phi_c(a)=
\begin{cases}
a-c\pmod3, & a\in\mathbb Z_3,\\
\mathtt N, & a=\mathtt N,
\end{cases}
\]
and set
$\delta_c(\gamma)=
(\phi_c(\gamma_s),\phi_c(\gamma_a),\phi_c(\gamma_t))$.
Then any legal solution for the 
$(n,\gamma,p_s,p_t,c,c')$-problem yields a legal solution for the 
$(n,\delta_c(\gamma),p_s,p_t,0,c'-c)$-problem of the same length, and vice versa. Moreover,

\[
 C_{\gamma}(n,p_s,p_t,c,c')
 =C_{\delta_c(\gamma)}(n,p_s,p_t,0,c'-c).
\]
\end{lemma}
\begin{proof}
Given a solution sequence $\mathcal S$ to the $(n,\gamma,p_s,p_t,c,c')$-problem, apply the  color relabeling
$\rho(x)=x-c\pmod3$ to every disk color and every peg constraint in every state of a
solution sequence. Let $\mathcal S'$ be the resulting sequence.
Since the same value is subtracted from every color modulo \(3\), two colors agree before normalization if and only if they agree afterward. Therefore, the color-matching rule is preserved.
The peg-color rule of Definition~\ref{def:cc-colored-pegs} is preserved for the same reason, since $\rho$ is also applied to the peg constraints.
In addition, $
 \rho(x+1)=\rho(x)+1\pmod3$,
so both base rules~\ref{item:3r} and~\ref{item:4r} 
are preserved. Unconstrained pegs
remain unconstrained. The initial color becomes $0$, the final color becomes $c'-c \pmod3$, and the
peg-color pattern becomes $\delta_c(\gamma)$. Therefore, $\mathcal S'$ is a solution sequence for the $(n,\delta_c(\gamma),p_s,p_t,0,c'-c)$-problem. Applying the inverse color replacement, namely, $\rho^{-1}(y)=y+c\pmod3$, proves
the opposite direction. Thus the color relabeling is a cost-preserving
bijection between the two sets of solution sequences.
\end{proof}



Consequently, for endpoint-compatible instances
with distinct initial and final colors, it suffices to study
$C_\gamma(n,0,1)$ with
$\gamma_s\in\{0,\mathtt{N}\}$ and
$\gamma_t\in\{1,\mathtt{N}\}$, and
$C_\gamma(n,0,2)$ with
$\gamma_s\in\{0,\mathtt{N}\}$ and
$\gamma_t\in\{2,\mathtt{N}\}$.
For unconstrained instances with equal initial
and final colors, the same normalization gives
$C_{\mathtt{NNN}}(n,c,c)=C_{\mathtt{NNN}}(n,0,0)$,
again with distinct source and target pegs.

\subsection{Directed Cyclic ToH and its relation to Cyclic-Colors ToH}

\begin{definition}[directed cyclic ToH]\label{def:cyclic-peg}
Pegs are arranged in the directed cycle
$p_1\to p_2\to p_3\to p_1$, and every move must follow this cyclic order. Denote by
$\CP(n,p_i,p_j)$ the minimum number of moves required to transfer $n$ disks from $p_i$ to
$p_j$.
\end{definition}

We use the following two formulas of Atkinson~\cite{atkinson1981}.
\begin{theorem}[Atkinson~\cite{atkinson1981}]\label{thm:cycle_3peg_A_C}
$
\CP(n,p_1,p_3)
=\frac{(1+\sqrt{3})^{n+2}-(1-\sqrt{3})^{n+2}}{4\sqrt{3}}-1$.
\end{theorem}

\begin{theorem}[Atkinson~\cite{atkinson1981}]\label{thm:cycle_3peg_A_B}
$
\CP(n,p_1,p_2)
=\frac{(1+\sqrt{3})^{n+1}-(1-\sqrt{3})^{n+1}}{2\sqrt{3}}-1$.
\end{theorem}

In particular,
$
 \CP(n,p_1,p_2)<\CP(n,p_1,p_3)\qquad(n\ge1)$.

\vspace{0.5em}


The next theorem explains why these directed cyclic-peg quantities appear throughout the
upper- and lower-bound arguments. Recall that in the abbreviated notation
$C_\gamma(n,c,c')$ the physical source and target are immaterial, by Lemma~\ref{lem:CCeq1}. The pegs
appearing in $\CP(n,p_i,p_j)$ instead refer to positions in the directed cyclic order.
We show that a color change from $c$ to the adjacent color $c+1$ corresponds to transfer to the
adjacent peg of the directed cyclic problem, regardless of the physical target in the
colored problem.

\begin{theorem}[Cyclic correspondence]\label{theo:Cyclic}
For every $n\ge1$ and every $c\in\mathbb Z_3$, with color arithmetic
taken modulo $3$,
\[
 C_{c\,(c+1)\,(c+2)}(n,c,c+2)=\CP(n,p_1,p_3),
\]
and
\[
 C_{c\,(c+2)\,(c+1)}(n,c,c+1)=\CP(n,p_1,p_2).
\]
\end{theorem}



\begin{proof}
By Lemma~\ref{lem:pegsCCeq2}, it suffices to prove the case $c=0$.

We first prove
$
C_{\mathtt{012}}(n,0,2)=\CP(n,p_1,p_3)$.
For proving 
$
C_{\mathtt{012}}(n,0,2)\le \CP(n,p_1,p_3)$,
let
$
\hat{\mathcal S}=(\hat s_0,\hat s_1,\ldots,\hat s_m)
$
be an optimal solution sequence of the directed cyclic ToH from $p_1$ to
$p_3$, where $m=\CP(n,p_1,p_3)$, and $
\hat{\mathcal S}$ is a solution sequence of uncolored states\chg{;} an uncolored state $\hat s$ is a function $\hat s:D\to P$ that records for each disk the peg it is placed on. We define a solution sequence $\mathcal S$ for the fully constrained cyclic ToH of the same length.

Assign colors $0,1,2$ to
$p_1,p_2,p_3$, respectively, and at every state assign to each disk the color
of the peg on which it lies. For $k=1,\ldots,m$, let $d^{(k)}$ be the disk moved in step $k$ of
$\hat{\mathcal S}$, and let $p_{i_k}$ be its destination peg, that is,
$\hat s_k(d^{(k)})=p_{i_k}$. Thus, when the $k$-th cyclic move places
$d^{(k)}$ on $p_{i_k}$, its new color is $i_k-1\pmod 3$.
Define $s_0$ to be the state in which 
the tower of $n$ disks lies on $p_1$ with color $0$, 
and for
$k=1,\ldots,m$ define $s_k$ from $s_{k-1}$ by
\[
  s_k(d_j) =
  \begin{cases}
    (i_k-1,\,p_{i_k}) & \text{if }d_j=d^{(k)},\\
    s_{k-1}(d_j)      & \text{otherwise.}
  \end{cases}
\]
Define $\mathcal{S}=(s_{0},\ldots,s_m)$. We show that $\mathcal{S}$ is a legal solution sequence to the fully constrained ToH.
Every directed cyclic move is of the form
$
p_1\to p_2$, $p_2\to p_3$, $p_3\to p_1$.
Hence the moved disk changes color by $+1\pmod 3$. Moreover, all disks on a
nonempty destination peg have the color assigned to that peg, so base rule~\ref{item:3r} is satisfied; the peg-color constraints are satisfied by
construction; and size legality (base rule~\ref{item:2r}) is inherited from $\hat{\mathcal S}$. 
The initial
state is the monochromatic color-$0$ tower on $p_1$, and the final state is the
monochromatic color-$2$ tower on $p_3$. Therefore $\mathcal{S}$ 
is a legal solution sequence of the $(n,\mathtt{012},0,2)$-problem, 
and thus
$
C_{\mathtt{012}}(n,0,2)\le \CP(n,p_1,p_3)$.

For the second inequality, let
$
\mathcal S=(s_0,s_1,\ldots,s_m)
$
be an optimal solution sequence of the $(n,\mathtt{012},0,2)$-problem, 
so that
$m=C_{\mathtt{012}}(n,0,2)$. 
Forget the colors and retain only the disk and
its destination peg in each move. Formally, for $k=1,\ldots,m$ let $d^{(k)}$ be the disk
moved in step $k$ of $\mathcal S$, and let $p_{i_k}$ be its destination peg. Define
$\hat s_0(d_j)=p_1$ for  $j=1,\ldots, n$, and for $k=1,\ldots,m$ define $\hat s_k$ from $\hat s_{k-1}$ by
\[
  \hat s_k(d_j) =
  \begin{cases}
    p_{i_k} & \text{if }d_j=d^{(k)},\\
    \hat s_{k-1}(d_j) & \text{otherwise.}
  \end{cases}
\]
Define $\hat{\mathcal{S}}=(\hat s_{0},\ldots,\hat s_m)$.
By Observation~\ref{obs:invariant}, every
disk lying on $p_1,p_2,p_3$ has color $0,1,2$, respectively. Since every
move increments the moved disk's color by one modulo $3$, a move from a peg
can only end on the unique peg whose prescribed color is one larger modulo 3. Hence
every move follows
$
p_1\to p_2\to p_3\to p_1$.
Therefore we obtain that $\hat{\mathcal{S}}$ is a legal solution sequence to the directed cyclic-ToH
from $p_1$ to $p_3$ of the same length $m$. Consequently
$
\CP(n,p_1,p_3)\le C_{\mathtt{012}}(n,0,2)$.
Combining the two inequalities proves the first equality.

We now prove
$
C_{\mathtt{021}}(n,0,1)=\CP(n,p_1,p_2)$, using similar ideas.
Keep the same directed cycle
$
p_1\to p_2\to p_3\to p_1
$
and assign colors $0,1,2$ to $p_1,p_2,p_3$, respectively.
This time, take $p_1$ as the source and $p_2$ as the target,
so that $p_3$ is the auxiliary peg. In the order
(source, auxiliary, target), the peg-color pattern is therefore
$\mathtt{021}$.
As in the first part, assigning each disk the color of its peg
turns every legal directed cyclic solution from $p_1$ to $p_2$
into a legal colored solution of the same length. Conversely,
forgetting the colors of any such colored solution gives a
legal directed cyclic solution from $p_1$ to $p_2$ of the same
length. Hence
$
C_{\mathtt{021}}(n,p_1,p_2,0,1)=\CP(n,p_1,p_2)$.
By Lemma~\ref{lem:CCeq1}, 
$
C_{\mathtt{021}}(n,0,1)
=C_{\mathtt{021}}(n,p_1,p_2,0,1)
$.
Thus,
$
C_{\mathtt{021}}(n,0,1)
=\CP(n,p_1,p_2)$.
This yields the general case by
Lemma~\ref{lem:pegsCCeq2}.
\end{proof}
The proof above also gives a length-preserving transformation of every
directed cyclic solution into a legal solution of the corresponding
fully constrained Cyclic-Colors instance. Together with
Lemmas~\ref{lem:CCeq1} and~\ref{lem:pegsCCeq2}, this allows us
to use directed cyclic algorithms for fully constrained recursive
calls with any physical source and target pegs and any initial color.






\section{Recursive Algorithms and Upper Bounds}\label{sec:ub}

The correspondence with directed cyclic ToH gives the following
upper bounds for unconstrained transfers.

\begin{corollary}[Upper bounds]
\label{cor:cyclic-upper-bounds}
For every $n\ge1$ and $c\in\mathbb Z_3$, with color arithmetic
taken modulo $3$,
\[
C_{\mathtt{NNN}}(n,c,c+1)
\le C_{c\,(c+2)\,(c+1)}(n,c,c+1)
=\CP(n,p_1,p_2),
\]
\[
C_{\mathtt{NNN}}(n,c,c+2)
\le C_{c\,(c+1)\,(c+2)}(n,c,c+2)
=\CP(n,p_1,p_3).
\]
\end{corollary}

\begin{proof}
Every legal solution of a fully constrained instance remains
legal when the peg-color constraints are removed. Therefore,
the optimal unconstrained cost is at most the optimal cost
of the corresponding fully constrained instance, proving
both inequalities.
By Theorem~\ref{theo:Cyclic}, the fully constrained instance
with peg colors $c,c+2,c+1$ and final color $c+1$ has optimal
cost $\CP(n,p_1,p_2)$, while the fully constrained instance
with peg colors $c,c+1,c+2$ and final color $c+2$ has optimal
cost $\CP(n,p_1,p_3)$. This proves the two equalities.
\end{proof}

Next, we construct recursive algorithms for the
$(n,\mathtt{NNN},0,0)$, $(n,\mathtt{NNN},0,1)$ and
$(n,\mathtt{NNN},0,2)$ problems and determine their exact costs.
For final color $2$, the resulting cost improves, for $n\ge3$,
the upper bound obtained from the corresponding fully constrained
instance in Corollary~\ref{cor:cyclic-upper-bounds}; for final
color $1$, it equals the optimal cost of the corresponding fully
constrained instance. The recursive calls require auxiliary
instances with fixed peg colors.

For an instance covered by these constructions, let
$\operatorname{Alg}_\gamma(n,p_s,p_t,c,c')$ denote the algorithm
returning both a solution sequence and its number of moves,
$A_\gamma(n,p_s,p_t,c,c')$.
We call an algorithm canonical when its source
peg is $p_1$, auxiliary peg is $p_2$, target peg is $p_3$,
and initial color is $0$. In this case, we write
$\operatorname{Alg}_\gamma(n,0,c')$ and $A_\gamma(n,0,c')$.
In every call, $\gamma=(\gamma_s,\gamma_a,\gamma_t)$ records
the constraints in source--auxiliary--target order. Define
\[
\mathcal F_1=
\{\mathtt{NNN},\mathtt{NN1},\mathtt{0NN},\mathtt{02N},\mathtt{N21}\},
\qquad
\mathcal F_2=
\{\mathtt{NN2},\mathtt{0NN},\mathtt{0N2},\mathtt{01N},\mathtt{N12}\}.
\]
For $n\ge2$, the first construction defines
$\operatorname{Alg}_\gamma(n,0,1)$ for $\gamma\in\mathcal F_1$
by moving the largest disk once; the second defines
$\operatorname{Alg}_\gamma(n,0,2)$ for $\gamma\in\mathcal F_2$
by moving it twice; and the third defines
$\operatorname{Alg}_{\mathtt{NNN}}(n,0,2)$ by moving it five times.
These constructions cover types of instances with distinct
initial and final colors. The fourth construction defines
$\operatorname{Alg}_{\mathtt{NNN}}(n,0,0)$ using three moves
of the largest disk and the same auxiliary routines,
without introducing additional auxiliary types.
We also use the optimal fully constrained routines
$\operatorname{Alg}_{\mathtt{012}}(n,0,2)$ and
$\operatorname{Alg}_{\mathtt{021}}(n,0,1)$ supplied by
Theorem~\ref{theo:Cyclic}.
We write $A_{\mathtt{012}}(n,0,2)$ and
$A_{\mathtt{021}}(n,0,1)$ for their numbers of moves, so that
$A_{\mathtt{012}}(n,0,2)=\CP(n,p_1,p_3)$ and
$A_{\mathtt{021}}(n,0,1)=\CP(n,p_1,p_2)$.

Recursive calls may have different source
and target pegs and a different initial color from those
of the canonical algorithms. 
We use the following convention for recursive calls with
different source and target pegs or a different initial color.
For a call with source peg $p_s$, target peg $p_t\ne p_s$,
initial color $c$, and final color $c'$, let $p_a$ be the
remaining peg. For a colored state $s$, define
$\lambda_{c,p_s,p_t}(s)$ by relabeling $p_s,p_a,p_t$ as
$p_1,p_2,p_3$, respectively, and subtracting $c$ modulo $3$
from every disk color.
The corresponding constrained pattern is $\delta_c(\gamma)$,
obtained by subtracting $c$ modulo $3$ from each fixed peg
color and leaving $\mathtt{N}$ unchanged, as in
Lemma~\ref{lem:pegsCCeq2}.

To implement such a call, run the canonical algorithm for
$(n,\delta_c(\gamma),0,c'-c)$, with color arithmetic taken
modulo $3$. Then apply $\lambda^{-1}_{c,p_s,p_t}$ to each
returned state and return the resulting sequence together
with the same move count.
This convention applies only when the canonical instance
is one of the types above, one of the two fully
constrained types, or the unconstrained instance with
initial and final color $0$ handled by
Algorithm~\ref{alg:NNN00}.

By Lemmas~\ref{lem:CCeq1} and~\ref{lem:pegsCCeq2},
the transformations described above preserve legality,
endpoints, and move counts.
In the pseudocode, transformed recursive calls are written
as canonical calls followed by the corresponding inverse
transformation.
Each recursive call returns states describing only the
$n-1$ smaller disks. After applying any required inverse
transformation, add the fixed disk $d_n$ to each state
on the peg and with the color it has during that call.
When concatenating consecutive segments, include their
shared endpoint only once.
Write $m_i$ for the move count returned by the $i$-th call.

The first three constructions use one another recursively
on $n-1$ disks. We therefore prove
Lemmas~\ref{lem:alg-NNN01}--\ref{lem:alg-NNN02}
simultaneously by induction on $n$, assuming that all
eleven types of instances on $n-1$ disks are solved
correctly and their move counts are returned correctly.
Fully constrained calls use the routines specified above.
The fourth construction uses these already established
routines.





\subsection
{Solution of the $(n,\gamma, 0,1)$-problem for $\gamma\in\mathcal F_1$}

\begin{figure}[htbp]
    \centering
    \includegraphics[width=\textwidth]{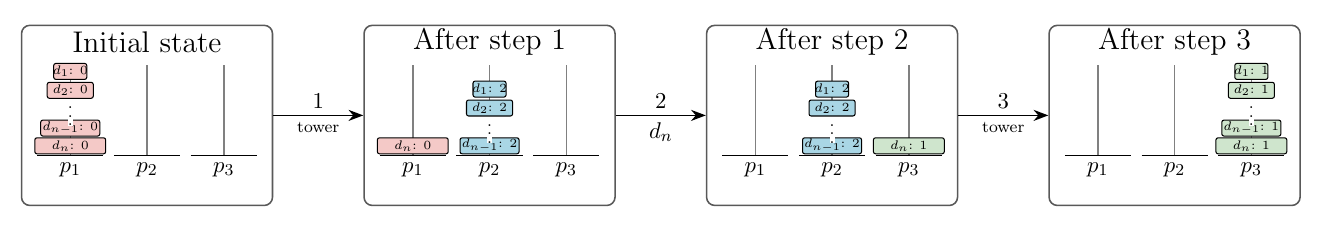}
    \caption{Solution of the $(n,\gamma, 0,1)$-problem for $\gamma\in\mathcal F_1$.}
    \label{fig:nnn01-construction}
\end{figure}

For $\gamma\in\mathcal F_1$ and \(n\ge2\), Algorithm~\ref{alg:NNN01}, shown in Figure~\ref{fig:nnn01-construction}, proceeds as follows:

    \begin{enumerate}
    \item Move the tower of the $n-1$ smallest disks from
    $p_1$ to $p_2$, ending with all $n-1$ smaller disks in color $2$.
    \item Move the largest disk $d_n$ from $p_1$ to $p_3$,
    changing its color to $1$.
    \item Move the tower of the $n-1$ smallest disks from
    $p_2$ to $p_3$, ending with all disks in color $1$.
\end{enumerate}
    
    For $\gamma\in\mathcal F_1$, the two canonical patterns are
$
\eta=(0,\gamma_t,\gamma_a)$,$\theta=\delta_2(\gamma_a,\gamma_s,1)$.

Here and below, a triple used as a subscript denotes its peg-color pattern.



\vspace{-2mm}
\BA\label{alg:NNN01}{{\bf
$\operatorname{Alg}_\gamma(n,0,1)$ for $\gamma\in\mathcal F_1$}}
\begin{enumerate}
\item If $n=1$, move $d_1$ from $p_1$ to $p_3$ in color $1$,
obtaining $s_1$, and return $((s_0,s_1),1)$.

\item If $n\ge2$:
\begin{enumerate}
\item Run $\operatorname{Alg}_\eta(n-1,0,2)$, obtaining a
sequence and count $m_1$.
Apply $\lambda^{-1}_{0,p_1,p_2}$ to each returned state
and extend it with $d_n$ fixed on $p_1$ in color $0$,
obtaining $(s_0,\ldots,s_{m_1})$.

\item Move $d_n$ from $p_1$ to $p_3$ in color $1$,
obtaining $s_{m_1+1}$.

\item Run $\operatorname{Alg}_\theta(n-1,0,2)$, obtaining a
sequence and count $m_2$.
Apply $\lambda^{-1}_{2,p_2,p_3}$ to each returned state
and extend it with $d_n$ fixed on $p_3$ in color $1$,
obtaining $(s_{m_1+1},\ldots,s_{m_1+1+m_2})$.

\item Set $m=m_1+1+m_2$ and return $((s_0,\ldots,s_m),m)$.
\end{enumerate}
\end{enumerate}
\EA

\begin{lemma}\label{lem:alg-NNN01}
For every $\gamma\in\mathcal F_1$ and $n\ge1$,
Algorithm~\ref{alg:NNN01} returns a legal solution of
$(n,\gamma,0,1)$ and its move count. Its initial value is
$A_\gamma(1,0,1)=1$, and, for $n\ge2$,
\[
A_\gamma(n,0,1)=A_\eta(n-1,0,2)+1+A_\theta(n-1,0,2).
\]
\end{lemma}
\begin{proof}
For $n=1$, the target is empty and either free or constrained to color $1$,
so the single move is legal. Let $n\ge2$ and assume the simultaneous
induction hypothesis. (Notice that $\eta$ and $\theta$ are either in $\mathcal F_1\cup \mathcal F_2$ or fully constrained). With $d_n$ fixed on $p_1$ in color $0$,
the effective constraints in the order $(p_1,p_3,p_2)$ are
$(0,\gamma_t,\gamma_a)=\eta$. By the induction hypothesis (or the cyclic
routine) and Lemma~\ref{lem:CCeq1}, the first transformed call legally
moves the smaller tower from $p_1$ to $p_2$ in color $2$.
The full-state extension is legal by Lemma~\ref{lem:induced-peg-color}.

Now $p_3$ is empty. Since $\gamma_t\in\{\mathtt N,1\}$, moving $d_n$
there in color $1$ is legal. With $d_n$ fixed there, the constraints in
source--auxiliary--target order $(p_2,p_1,p_3)$ are
$(\gamma_a,\gamma_s,1)$. Subtracting the initial color $2$ gives
$\theta$, with final color $2$ in canonical coordinates.
The induction hypothesis (or the cyclic routine), together with
Lemmas~\ref{lem:CCeq1} and~\ref{lem:pegsCCeq2}, therefore shows that the
second transformed call legally transfers the smaller tower from $p_2$
in color $2$ to $p_3$ in color $1$.
After extension, the endpoints agree and the concatenated sequence ends
with all $n$ disks on $p_3$ in color $1$.
The transformations preserve move counts, so the returned count is
$m_1+1+m_2$, proving the recurrence.
\end{proof}

\subsection
{Solution of the $(n,\gamma, 0,2)$-problem for $\gamma\in\mathcal F_2$}

\begin{figure}[htbp]
    \centering
    \includegraphics[width=\textwidth]{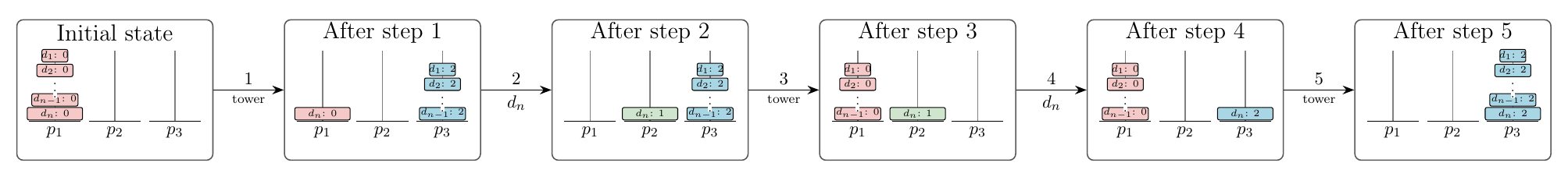}
    \caption{Solution of the $(n,\gamma, 0,2)$-problem for $\gamma\in\mathcal F_2$.}
    \label{fig:five-step-construction}
\end{figure}

For $\gamma\in\mathcal F_2$ and \(n\ge2\), Algorithm~\ref{alg:0N202}, shown in Figure~\ref{fig:five-step-construction},  proceeds as follows:

\begin{enumerate}
    \item Move the tower of $n-1$ smallest disks from $p_1$ to $p_3$, ending with all $n-1$ smaller disks in color $2$.
        \item Move the largest disk $d_n$ from $p_1$ to $p_2$ changing its color to $1$.
        \item Move the tower of $n-1$ smallest disks from $p_3$ back to $p_1$
    ending with all $n-1$ smaller disks in color $0$.
    \item Move the largest disk $d_n$ from $p_2$ to $p_3$ changing its color to $2$.
    \item Move the tower of $n-1$ smallest disks from $p_1$ to $p_3$ ending with all disks in color
    $2$.
\end{enumerate}

 For $\gamma\in\mathcal F_2$, the canonical patterns are
$
\eta=(0,\gamma_a,\gamma_t)$,$
\theta=\delta_2(\gamma_t,1,\gamma_s)$, $
\zeta=(\gamma_s,\gamma_a,2)$.


\vspace{-2mm}
\BA\label{alg:0N202}{{\bf
$\operatorname{Alg}_\gamma(n,0,2)$ for $\gamma\in\mathcal F_2$}}
\begin{enumerate}
\item If $n=1$, move $d_1$ from $p_1$ to $p_2$ in color $1$,
obtaining $s_1$, and then to $p_3$ in color $2$,
obtaining $s_2$. Return $((s_0,s_1,s_2),2)$.

\item If $n\ge2$:
\begin{enumerate}
\item Run $\operatorname{Alg}_\eta(n-1,0,2)$, obtaining a
sequence and count $m_1$.
Extend each state with $d_n$ fixed on $p_1$ in color $0$,
obtaining $(s_0,\ldots,s_{m_1})$.

\item Move $d_n$ from $p_1$ to $p_2$ in color $1$,
obtaining $s_{m_1+1}$.

\item Run $\operatorname{Alg}_\theta(n-1,0,1)$, obtaining a
sequence and count $m_2$.
Apply $\lambda^{-1}_{2,p_3,p_1}$ to each returned state
and extend it with $d_n$ fixed on $p_2$ in color $1$,
obtaining $(s_{m_1+1},\ldots,s_{m_1+m_2+1})$.

\item Move $d_n$ from $p_2$ to $p_3$ in color $2$,
obtaining $s_{m_1+m_2+2}$.

\item Run $\operatorname{Alg}_\zeta(n-1,0,2)$, obtaining a
sequence and count $m_3$.
Extend each state with $d_n$ fixed on $p_3$ in color $2$,
obtaining $(s_{m_1+m_2+2},\ldots,s_{m_1+m_2+m_3+2})$.

\item Set $m=m_1+m_2+m_3+2$ and return
$((s_0,\ldots,s_m),m)$.
\end{enumerate}
\end{enumerate}
\EA

\begin{lemma}\label{lem:alg-0N202}
For every $\gamma\in\mathcal F_2$ and $n\ge1$,
Algorithm~\ref{alg:0N202} returns a legal solution of
$(n,\gamma,0,2)$ and its move count. Its initial value is
$A_\gamma(1,0,2)=2$, and, for $n\ge2$,
\[
A_\gamma(n,0,2)=A_\eta(n-1,0,2)+A_\theta(n-1,0,1)
 +A_\zeta(n-1,0,2)+2.
\]
\end{lemma}
\begin{proof}
For $n=1$, both moves are legal because
$\gamma_a\in\{\mathtt N,1\}$ and $\gamma_t\in\{\mathtt N,2\}$.

Let $n\ge2$ and assume the simultaneous induction hypothesis. (Again, notice that $\eta$, $\theta$ and  $\zeta$ are either in $\mathcal F_1\cup \mathcal F_2$ or fully constrained).
With $d_n$ fixed on $p_1$ in color $0$, the effective pattern is $\eta$.
The first call legally transfers the smaller tower to $p_3$ in color $2$,
by the induction hypothesis or Theorem~\ref{theo:Cyclic}.
Its extension is legal by Lemma~\ref{lem:induced-peg-color}.
This exposes $d_n$ and leaves $p_2$ empty, so moving $d_n$ there in
color $1$ respects its constraint.

With $d_n$ fixed on $p_2$, the effective constraints for the transfer
from $p_3$ to $p_1$ are $(\gamma_t,1,\gamma_s)$ in role order.
The initial and final colors are $2,0$; subtracting $2$ gives $\theta$
and colors $0,1$. By the induction hypothesis or the cyclic routine,
and the transformations in Lemmas~\ref{lem:CCeq1} and~\ref{lem:pegsCCeq2},
the middle call followed by $\lambda^{-1}_{2,p_3,p_1}$ legally returns
the smaller tower to $p_1$ in color $0$. Restoring the fixed $d_n$
preserves legality.

The peg $p_3$ is now empty, so $d_n$ can move there in color $2$.
Its induced constraint gives the effective pattern $\zeta$ for the
last call. That call legally transfers the smaller tower from $p_1$
to $p_3$ in color $2$. After extension, all segment endpoints match,
and the final state is the required $n$-disk tower.
The transformations preserve counts by
Lemmas~\ref{lem:CCeq1} and~\ref{lem:pegsCCeq2}; adding the two moves
of $d_n$ gives $m_1+m_2+m_3+2$ and the stated recurrence.
\end{proof}

\subsection
{Solution of the $(n,\mathtt{NNN}, 0,2)$-problem }

\begin{figure}[htbp]
    \centering
    \includegraphics[width=\textwidth]{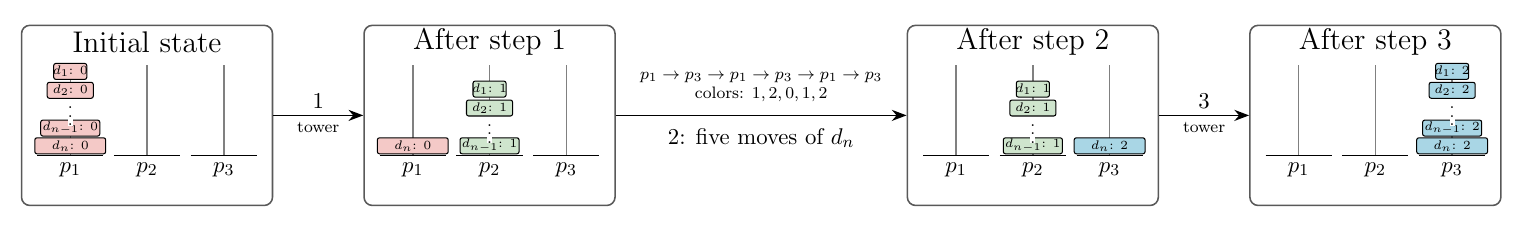}
    \caption{
    Solution of the $(n,\mathtt{NNN}, 0,2)$-problem.}
    \label{fig:nnn02-construction}
\end{figure}

For the $(n,\mathtt{NNN},0,2)$-problem and $n\ge2$, Algorithm~\ref{alg:NNN02}, shown in Figure~\ref{fig:nnn02-construction},  proceeds as follows:
\begin{enumerate}
    \item Move the tower of $n-1$ smallest disks from $p_1$ to $p_2$ ending with all $n-1$ smaller disks in color $1$.
    \item Move the largest disk $d_n$ 
    five times, alternating between $p_1$  and $p_3$, with successive colors $1,2,0,1,2$, and ending on $p_3$.
    \item Move the tower of $n-1$ smallest disks from $p_2$ to $p_3$ ending with all disks in color $2$.
\end{enumerate}

\vspace{-2mm}
\BA\label{alg:NNN02}{{\bf
$\operatorname{Alg}_{\mathtt{NNN}}(n,0,2)$}}
\begin{enumerate}
\item If $n=1$, move $d_1$ from $p_1$ to $p_2$ in color $1$,
obtaining $s_1$, and then to $p_3$ in color $2$,
obtaining $s_2$. Return $((s_0,s_1,s_2),2)$.

\item If $n\ge2$:
\begin{enumerate}
\item Run $\operatorname{Alg}_{\mathtt{0NN}}(n-1,0,1)$,
obtaining a sequence and count $m_1$.
Apply $\lambda^{-1}_{0,p_1,p_2}$ to each returned state
and extend it with $d_n$ fixed on $p_1$ in color $0$,
obtaining $(s_0,\ldots,s_{m_1})$.

\item Move $d_n$ along
$p_1\to p_3\to p_1\to p_3\to p_1\to p_3$,
with successive colors $1,2,0,1,2$, obtaining
$s_{m_1+1},\ldots,s_{m_1+5}$.

\item Run $\operatorname{Alg}_{\mathtt{NN1}}(n-1,0,1)$,
obtaining a sequence and count $m_2$.
Apply $\lambda^{-1}_{1,p_2,p_3}$ to each returned state
and extend it with $d_n$ fixed on $p_3$ in color $2$,
obtaining $(s_{m_1+5},\ldots,s_{m_1+5+m_2})$.

\item Set $m=m_1+5+m_2$ and return $((s_0,\ldots,s_m),m)$.
\end{enumerate}
\end{enumerate}
\EA

\begin{lemma}\label{lem:alg-NNN02}
For every $n\ge1$, Algorithm~\ref{alg:NNN02} returns a legal solution of
$(n,\mathtt{NNN},0,2)$ and its move count. Its initial value is
$A_{\mathtt{NNN}}(1,0,2)=2$, and, for $n\ge2$,
\[
\label{eq:A-NNN-02-norm}
A_{\mathtt{NNN}}(n,0,2)=A_{\mathtt{0NN}}(n-1,0,1)
 +A_{\mathtt{NN1}}(n-1,0,1)+5.
 \]
\end{lemma}
\begin{proof}
Both calls belong to the first construction. For $n=1$, the two moves
are legal and reach $p_3$ in color $2$. Let $n\ge2$ and assume the
simultaneous induction hypothesis. With $d_n$ fixed on $p_1$ in color $0$,
the effective role pattern for the first transfer is $\mathtt{0NN}$.
The first call, transformed by $\lambda^{-1}_{0,p_1,p_2}$ and extended
with $d_n$, therefore legally transfers the smaller tower to $p_2$
in color $1$, by Lemmas~\ref{lem:CCeq1} and~\ref{lem:induced-peg-color}.

The five moves of $d_n$ have empty free destinations, so they are legal
and leave it on $p_3$ in color $2$. The smaller tower remains on $p_2$
in color $1$. The final transfer has role pattern $\mathtt{NN2}$ and
colors $1,2$, which normalize to $\mathtt{NN1}$ and colors $0,1$.
By the induction hypothesis and Lemmas~\ref{lem:CCeq1} and~\ref{lem:pegsCCeq2},
applying $\lambda^{-1}_{1,p_2,p_3}$ to the second returned sequence
pointwise gives a legal transfer onto $d_n$. Its full-state extension
joins the preceding state and ends with the required tower on $p_3$.
The transformations preserve the two counts, giving $m_1+5+m_2$.
Together with the preceding two cases, this completes the simultaneous
correctness induction for all eleven instances.
\end{proof}

\subsection{Solution of the $(n,\mathtt{NNN},0,0)$-problem}
\begin{figure}[htbp]
    \centering
    \includegraphics[width=\textwidth]{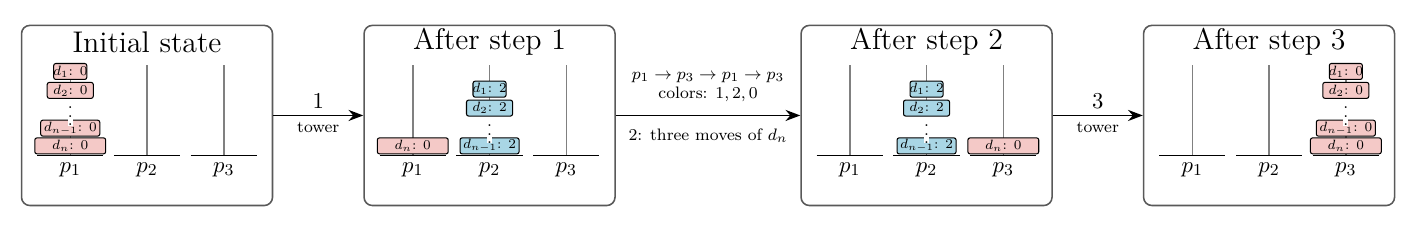}
    \caption{Solution of the $(n,\mathtt{NNN},0,0)$-problem.}
    \label{fig:nnn00-construction}
\end{figure}

For identical initial and final colors, we consider only the
unconstrained instance $\mathtt{NNN}$. Its construction uses
the auxiliary instances $(n-1,\mathtt{0NN},0,2)$ and,
after color normalization, $(n-1,\mathtt{NN1},0,1)$,
both of which are already handled by the preceding
constructions. 
For the $(n,\mathtt{NNN},0,0)$-problem and $n\ge2$,
Algorithm~\ref{alg:NNN00}, shown in Figure~\ref{fig:nnn00-construction}, proceeds as follows:
\begin{enumerate}
\item Move the tower of $n-1$ smallest disks from $p_1$ to $p_2$ ending with all $n-1$ smaller disks in color $2$.
\item Move the largest disk $d_n$ three times, alternating between $p_1$ and $p_3$, with successive colors $1,2,0$, and ending on $p_3$.
\item Move the tower of $n-1$ smallest disks from $p_2$ to $p_3$ ending with all disks in color $0$.
\end{enumerate}

\vspace{-2mm}
\BA\label{alg:NNN00}{{\bf
$\operatorname{Alg}_{\mathtt{NNN}}(n,0,0)$}}
\begin{enumerate}
\item If $n=1$, move $d_1$ along
$p_1\to p_3\to p_1\to p_3$,
with successive colors $1,2,0$, obtaining $s_1,s_2,s_3$.
Return $((s_0,s_1,s_2,s_3),3)$.

\item If $n\ge2$:
\begin{enumerate}
\item Run $\operatorname{Alg}_{\mathtt{0NN}}(n-1,0,2)$,
obtaining a sequence and count $m_1$.
Apply $\lambda^{-1}_{0,p_1,p_2}$ to each returned state
and extend it with $d_n$ fixed on $p_1$ in color $0$,
obtaining $(s_0,\ldots,s_{m_1})$.

\item Move $d_n$ along $p_1\to p_3\to p_1\to p_3$,
with successive colors $1,2,0$, obtaining
$s_{m_1+1},s_{m_1+2},s_{m_1+3}$.

\item Run $\operatorname{Alg}_{\mathtt{NN1}}(n-1,0,1)$,
obtaining a sequence and count $m_2$.
Apply $\lambda^{-1}_{2,p_2,p_3}$ to each returned state
and extend it with $d_n$ fixed on $p_3$ in color $0$,
obtaining $(s_{m_1+3},\ldots,s_{m_1+3+m_2})$.

\item Set $m=m_1+3+m_2$ and return $((s_0,\ldots,s_m),m)$.
\end{enumerate}
\end{enumerate}
\EA

\begin{lemma}\label{lem:alg-NNN00}
For every $n\ge1$, Algorithm~\ref{alg:NNN00} returns a legal solution of
$(n,\mathtt{NNN},0,0)$ and its move count. Its initial value is
$A_{\mathtt{NNN}}(1,0,0)=3$, and, for $n\ge2$,
\[
A_{\mathtt{NNN}}(n,0,0)=A_{\mathtt{0NN}}(n-1,0,2)
 +A_{\mathtt{NN1}}(n-1,0,1)+3.
\]
\end{lemma}
\begin{proof}
For $n=1$, the three moves are legal and end on $p_3$ in color $0$.
Let $n\ge2$. With $d_n$ fixed on $p_1$ in color $0$,
the effective role pattern for the first transfer is $\mathtt{0NN}$.
By Lemma~\ref{lem:alg-0N202}, the first call returns a legal solution.
Its transformation and extension legally transfer the smaller tower
to $p_2$ in color $2$, by Lemmas~\ref{lem:CCeq1} and~\ref{lem:induced-peg-color}.

The three moves of $d_n$ have empty free destinations and are therefore legal.
They leave $d_n$ on $p_3$ in color $0$, while the smaller tower remains
on $p_2$ in color $2$. The final transfer has role pattern
$\mathtt{NN0}$ and endpoint colors $2,0$, which normalize to
$\mathtt{NN1}$ and colors $0,1$.
By Lemma~\ref{lem:alg-NNN01} and the transformations in
Lemmas~\ref{lem:CCeq1} and~\ref{lem:pegsCCeq2}, the second call,
after applying $\lambda^{-1}_{2,p_2,p_3}$, legally transfers the smaller tower
onto $d_n$. Its full-state extension is legal by
Lemma~\ref{lem:induced-peg-color}. All segment endpoints agree,
and the final state is the required color-$0$ tower on $p_3$.
The transformations preserve counts, giving $m_1+3+m_2$ and the stated recurrence.
\end{proof}

\subsection{Exact Algorithmic Costs and Comparison with Fully Constrained Instances}

Substituting the peg-color patterns into the first three constructions yields
a closed system of eleven recurrences.
The recurrence for the case of the same initial and final colors in Lemma~\ref{lem:alg-NNN00} depends only on this system.
For fully constrained cyclic calls,
Theorem~\ref{theo:Cyclic} gives
$A_{\mathtt{012}}(n-1,0,2)=\CP(n-1,p_1,p_3)$
and $A_{\mathtt{021}}(n-1,0,1)=\CP(n-1,p_1,p_2)$,
with explicit formulas given in
Theorems~\ref{thm:cycle_3peg_A_C}
and~\ref{thm:cycle_3peg_A_B}, respectively.
Thus, for $n\ge2$,
\begingroup
\small
\setlength{\jot}{3pt}
\begin{equation}\label{eq:upper-bound-recurrences}
\begin{aligned}
A_{\mathtt{NNN}}(n,0,1)
&=A_{\mathtt{0NN}}(n-1,0,2)
 +A_{\mathtt{NN2}}(n-1,0,2)+1,\\
A_{\mathtt{NNN}}(n,0,2)
&=A_{\mathtt{0NN}}(n-1,0,1)
 +A_{\mathtt{NN1}}(n-1,0,1)+5,\\
A_{\mathtt{NN1}}(n,0,1)
&=A_{\mathtt{01N}}(n-1,0,2)
 +A_{\mathtt{NN2}}(n-1,0,2)+1,\\
A_{\mathtt{NN2}}(n,0,2)
&=A_{\mathtt{0N2}}(n-1,0,2)
 +A_{\mathtt{02N}}(n-1,0,1)
 +A_{\mathtt{NN2}}(n-1,0,2)+2,\\
A_{\mathtt{0NN}}(n,0,1)
&=A_{\mathtt{0NN}}(n-1,0,2)
 +A_{\mathtt{N12}}(n-1,0,2)+1,\\
A_{\mathtt{0NN}}(n,0,2)
&=A_{\mathtt{0NN}}(n-1,0,2)
 +A_{\mathtt{N21}}(n-1,0,1)
 +A_{\mathtt{0N2}}(n-1,0,2)+2,\\
A_{\mathtt{0N2}}(n,0,2)
&=2A_{\mathtt{0N2}}(n-1,0,2)
 +\CP(n-1,p_1,p_2)+2,\\
A_{\mathtt{02N}}(n,0,1)
&=A_{\mathtt{0N2}}(n-1,0,2)
 +\CP(n-1,p_1,p_3)+1,\\
A_{\mathtt{01N}}(n,0,2)
&=A_{\mathtt{01N}}(n-1,0,2)
 +A_{\mathtt{N21}}(n-1,0,1)
 +\CP(n-1,p_1,p_3)+2,\\
A_{\mathtt{N21}}(n,0,1)
&=\CP(n-1,p_1,p_3)
 +A_{\mathtt{0N2}}(n-1,0,2)+1,\\
A_{\mathtt{N12}}(n,0,2)
&=\CP(n-1,p_1,p_3)
 +A_{\mathtt{02N}}(n-1,0,1)
 +A_{\mathtt{N12}}(n-1,0,2)+2.
\end{aligned}
\end{equation}
\endgroup
The initial values for the instances listed above are
$A_\gamma(1,0,1)=1$ and $A_\gamma(1,0,2)=2$,
according to the prescribed final color.



\vspace{0.5cm}
We next solve  the system~\eqref{eq:upper-bound-recurrences}. To state the solutions compactly, define
\[
 x_n=\frac{(1+\sqrt3)^n-(1-\sqrt3)^n}{2\sqrt3},\qquad
 B_n=x_{n+1}-1,\qquad
 D_n=x_{n+1}+x_n-1.
\]
Then $x_1=1$, $x_2=2$, and
$
 x_{n+2}=2x_{n+1}+2x_n$,
$
 x_n+x_{n-1}=\frac{x_{n+1}}2$.
The two quantities $B_n$ and $D_n$ are the two principal forms that occur among
the auxiliary algorithm lengths.



\begin{lemma}\label{theo:solution}
For every $n\ge1$,
\begingroup
\small
\[
\begin{aligned}
A_{\mathtt{N12}}(n,0,2)
&=A_{\mathtt{01N}}(n,0,2)
=A_{\mathtt{0N2}}(n,0,2)
=A_{\mathtt{0NN}}(n,0,2)
=A_{\mathtt{NN2}}(n,0,2)
=x_{n+1}+x_n-1,\\
A_{\mathtt{N21}}(n,0,1)
&=A_{\mathtt{02N}}(n,0,1)
=A_{\mathtt{0NN}}(n,0,1)
=A_{\mathtt{NN1}}(n,0,1)
=A_{\mathtt{NNN}}(n,0,1)
=x_{n+1}-1.
\end{aligned}
\]
\endgroup
Moreover, $A_{\mathtt{NNN}}(1,0,0)=3$ and
$A_{\mathtt{NNN}}(1,0,2)=2$, while for every $n\ge2$,
\[
\begin{aligned}
A_{\mathtt{NNN}}(n,0,0)&=2x_n+x_{n-1}+1,\\
A_{\mathtt{NNN}}(n,0,2)&=2x_n+3.
\end{aligned}
\]
\end{lemma}

\begin{proof}
We prove the formulas for instances with distinct initial and final colors simultaneously by induction on $n$.
For $n=1$, the algorithms in the first group return two moves,
and those in the second group return one move, agreeing with
$D_1=2$ and $B_1=1$. Also, $A_{\mathtt{NNN}}(1,0,2)=2$.

Let $n\ge2$ and assume that all formulas hold for $n-1$.
Using $D_{n-1}=x_n+x_{n-1}-1$, $B_{n-1}=x_n-1$, and
$x_n+x_{n-1}=x_{n+1}/2$, the move-count recurrences give
\begingroup
\small
\setlength{\jot}{1pt}
\begin{align*}
A_{\mathtt{0N2}}(n,0,2)
&=2D_{n-1}+x_n+1\\
&=2(x_n+x_{n-1}-1)+x_n+1
=x_{n+1}+x_n-1=D_n;\\
A_{\mathtt{N21}}(n,0,1)
&=A_{\mathtt{02N}}(n,0,1)
=D_{n-1}+\frac{x_{n+1}}2\\
&=(x_n+x_{n-1}-1)+\frac{x_{n+1}}2
=x_{n+1}-1=B_n;\\
A_{\mathtt{N12}}(n,0,2)
&=A_{\mathtt{01N}}(n,0,2)
=D_{n-1}+B_{n-1}+\frac{x_{n+1}}2+1\\
&=\frac{x_{n+1}}2-1+(x_n-1)+\frac{x_{n+1}}2+1
=x_{n+1}+x_n-1=D_n;\\
A_{\mathtt{0NN}}(n,0,2)
&=A_{\mathtt{NN2}}(n,0,2)
=2D_{n-1}+B_{n-1}+2\\
&=2(x_n+x_{n-1}-1)+(x_n-1)+2
=x_{n+1}+x_n-1=D_n;\\
A_{\mathtt{0NN}}(n,0,1)
&=A_{\mathtt{NN1}}(n,0,1)
=A_{\mathtt{NNN}}(n,0,1)=2D_{n-1}+1\\
&=2(x_n+x_{n-1}-1)+1=x_{n+1}-1=B_n;\\
A_{\mathtt{NNN}}(n,0,2)
&=2B_{n-1}+5=2(x_n-1)+5=2x_n+3.
\end{align*}
\endgroup
Thus every recurrence preserves the asserted formula,
completing the simultaneous induction.
For equal initial and final colors, the initial value is given by Lemma~\ref{lem:alg-NNN00}.
For $n\ge2$, its recurrence and the formulas just proved give
\small
\[
\begin{aligned}
A_{\mathtt{NNN}}(n,0,0)
&=D_{n-1}+B_{n-1}+3\\
&=(x_n+x_{n-1}-1)+(x_n-1)+3=2x_n+x_{n-1}+1.
\end{aligned}
\]
\end{proof}

\begin{corollary}\label{cor:ub}
The exact algorithmic costs for the three possible final colors,
with initial color $0$, are as follows.
$A_{\mathtt{NNN}}(1,0,0)=3$, and, for $n\ge2$,
\[
\begin{aligned}
A_{\mathtt{NNN}}(n,0,0)
&=\frac{(3+2\sqrt3)(1+\sqrt3)^{n-1}}{2\sqrt3}
-\frac{(3-2\sqrt3)(1-\sqrt3)^{n-1}}{2\sqrt3}+1.
\end{aligned}
\]

For every $n\ge1$,
\[
A_{\mathtt{NNN}}(n,0,1)
=
\frac{(1+\sqrt{3})^{n+1}-(1-\sqrt{3})^{n+1}}{2\sqrt{3}}-1,
\]
\[
A_{\mathtt{NNN}}(n,0,2)
=
\begin{cases}
2 & n=1,\\[4pt]
\dfrac{(1+\sqrt{3})^n-(1-\sqrt{3})^n}{\sqrt{3}}+3
& n\ge2.
\end{cases}
\]

\end{corollary}


\begin{proof}
Substitute the definition of $x_n$ into
$A_{\mathtt{NNN}}(n,0,1)=x_{n+1}-1$ and, for $n\ge2$,
$A_{\mathtt{NNN}}(n,0,2)=2x_n+3$ from
Lemma~\ref{theo:solution}. The value for $n=1$ is the exceptional base case
in that lemma.
The formula for $A_{\mathtt{NNN}}(n,0,0)$ follows in the same way by substituting the definition of $x_n$ into $2x_n+x_{n-1}+1$ for $n\ge2$, with initial value $3$.
\end{proof}


\begin{proposition}[Comparison with fully constrained instances]
\label{prop:fully-colored-comparison}
For every $n\ge1$,
$A_{\mathtt{NNN}}(n,0,1)=C_{\mathtt{021}}(n,0,1)$.
For every $n\ge3$,
$A_{\mathtt{NNN}}(n,0,2)<C_{\mathtt{012}}(n,0,2)$.
Moreover,
\[
 \lim_{n\to\infty}
 \frac{A_{\mathtt{NNN}}(n,0,2)}{C_{\mathtt{012}}(n,0,2)}
 =4-2\sqrt3.
\]
\end{proposition}
\begin{proof}
By Theorem~\ref{theo:Cyclic} and the exact move counts
for directed cyclic ToH, we obtain
$
 C_{\mathtt{021}}(n,0,1)=x_{n+1}-1$,
 $C_{\mathtt{012}}(n,0,2)=\frac{x_{n+2}}2-1$.
The first assertion follows from Lemma~\ref{theo:solution}.
For the second, 
using $x_{n+2}=2x_{n+1}+2x_n$
,  we obtain
\[
\begin{aligned}
C_{\mathtt{012}}(n,0,2)-A_{\mathtt{NNN}}(n,0,2)
&=\left(\frac{x_{n+2}}{2}-1\right)-(2x_n+3)\\
&=x_{n+1}-x_n-4
=x_n+2x_{n-1}-4
>0.
\end{aligned}
\]
The last inequality follows from $x_n\ge6$ and
$x_{n-1}\ge2$ for $n\ge3$.
Finally, the exact formula for $x_n$ gives
\[
 \lim_{n\to\infty}
 \frac{A_{\mathtt{NNN}}(n,0,2)}{C_{\mathtt{012}}(n,0,2)}= \lim_{n\to\infty}\frac{2x_n+3}{x_{n+2}/2-1}
 =4-2\sqrt3.
\]
\end{proof}



Since each constructed algorithm gives a legal
solution, $C_\gamma(n,c,c')\le A_\gamma(n,c,c')$ for every
instance covered by the constructions. Thus the exact move
counts established above provide explicit upper bounds on
the optimal costs. In Section~\ref{sec:lb}, we derive lower
bounds that hold for every legal solution.

\section{Lower Bounds }\label{sec:lb}




We prove explicit lower bounds on the optimal number of moves
for unconstrained instances with arbitrary initial and final colors.
We first establish the bounds for initial color $0$ and final
color in $\{0,1,2\}$, and then apply Lemma~\ref{lem:pegsCCeq2}
to obtain the bounds for every initial color $c\in\mathbb Z_3$.
The argument identifies disjoint segments that every legal
solution must contain and adds lower bounds on their lengths.

\begin{theorem}[Explicit lower bounds]\label{thm:explicit-lower-bounds}\label{thm:main-lower-bound}
For every $n\ge3$ and $c\in\mathbb Z_3$, with color arithmetic taken modulo $3$,
\[
C_{\mathtt{NNN}}(n,c,c)\ge x_n+7,\quad
C_{\mathtt{NNN}}(n,c,c+1)\ge x_n+5,\quad
C_{\mathtt{NNN}}(n,c,c+2)\ge x_n+6.
\]
For $n=3$, $C_{\mathtt{NNN}}(3,c,c)\ge 15$, $C_{\mathtt{NNN}}(3,c,c+1)\ge 13$, and $C_{\mathtt{NNN}}(3,c,c+2)\ge 14$. 
\end{theorem}

We first prove lower bounds for auxiliary instances in which
some pegs have color constraints. 
We then use these bounds to
derive lower bounds for the instances with one constrained
peg. In an unconstrained instance, the largest disk remains
fixed before its first move and after its last move.
During each of these two segments, its peg therefore acts
as a constrained peg for the smaller disks. Applying the
bounds for instances with one constrained peg to these
two disjoint segments, and adding the moves of the largest
disk, proves Theorem~\ref{thm:explicit-lower-bounds}.
The two bounds for instances with one constrained peg
are established simultaneously by induction in
Lemma~\ref{lem:quantitative-auxiliary}, using the fully constrained
costs and Lemma~\ref{lem:prefix-suffix}.

\begin{lemma}[Same-color obstruction]\label{lem:dif-colors}
Let $n\ge3$. Suppose that, in a colored state occurring in a solution sequence,
the tower of the $n-1$ smallest disks is on a peg $p$ and all its disks have
color $c$. Suppose further that a second peg $p'\neq p$ is effectively
constrained to color $c$: either $p'$ is a fixed peg of color $c$, or $d_n$ is
fixed on $p'$ with color $c$ during the part of the solution under
consideration. Then, during any continuation in which $d_n$ remains fixed,
the tower of the $n-1$ smallest disks cannot be transferred from $p$
to another peg.
\end{lemma}

\begin{proof}
Let $p''$ be the third peg. Since the $n-1$ smallest disks form a monochromatic
tower on $p$, the only disk that can move from that tower is $d_1$. After such
a move, $d_1$ has color $c+1$. It cannot be placed on $p'$, which accepts only
color $c$, so its only possible destination is $p''$.

Now $d_1$ lies on $p''$ with color $c+1$. Because $n\ge3$, the disk $d_2$
remains on top of the nonempty tower on $p$. If $d_2$ were moved, its new color
would be $c+1$; it could not be placed on the color-$c$ peg $p'$, and it could
not be placed on $p''$ because $d_1$ is smaller. Thus $d_2$ cannot move.
Likewise, if $d_1$ moves again, its new color is $c+2$, so it cannot be placed
on $p'$; nor can it be returned to the nonempty tower on $p$, whose top disk
has color $c$. Hence no legal smaller-disk move is available after the move
of $d_1$. Since $d_n$ remains fixed throughout the continuation, the smaller
tower cannot be transferred to another peg.
\end{proof}

\begin{claim}[Prefix obstruction]\label{clm:prefix-obstruction}
Let $n\ge3$, and consider a legal prefix starting with all $n$ disks
on $p_1$ in color $0$, during which $d_n$ remains fixed.
The prefix cannot end at a state $s_t$ in which the $n-1$ smallest
disks form a color-$0$ tower on a peg $p\in\{p_2,p_3\}$.
\end{claim}

\begin{proof}
Suppose such a prefix exists. By Lemma~\ref{lem:induced-peg-color},
the prefix induces an $(n-1)$-disk instance in which $p_1$ is
constrained to color $0$. In this instance, $d_{n-1}$ is the largest
disk, so Lemma~\ref{lem:rec} applies to its moves.
Consider the last move of
$d_{n-1}$ in the prefix. This move places $d_{n-1}$ on $p$ in
color $0$, so its color immediately before the move is $2$.
It cannot move from $p_1$, since the fixed disk $d_n$ constrains
all disks on $p_1$ to color $0$. Thus it moves from the third
peg $r\notin\{p_1,p\}$.

Immediately before this move, the $n-2$ smaller disks must all
lie on $p_1$, by the separation argument of Lemma~\ref{lem:rec}.
They all have color $0$. After the move, both $d_n$ on $p_1$
and $d_{n-1}$ on $p$ remain fixed until $s_t$. Hence both pegs
are effectively constrained to color $0$ by
Lemma~\ref{lem:induced-peg-color}. The remaining part of the
prefix must transfer the $n-2$ smallest disks from $p_1$ to $p$.

For $n\ge4$, the tower of the $n-2$ smallest disks contains
at least two disks.
Apply Lemma~\ref{lem:dif-colors} to the induced
$(n-1)$-disk instance: its largest disk $d_{n-1}$ remains fixed
on $p$ in color $0$, and the $n-2$ smaller disks form a
color-$0$ tower on $p_1$. The fixed disk $d_n$ is represented
by the color-$0$ constraint on $p_1$.
The lemma therefore prevents this smaller tower from being
transferred from $p_1$ to $p$:
$d_1$ can only move to $r$ in color $1$, after which no smaller
disk can move. For $n=3$, the single smaller disk $d_1$ can only
move to $r$ in color $1$ and is then stuck, since its next
color would be $2$ whereas both $p_1$ and $p$ accept only
color $0$. In either case the prefix cannot reach $s_t$.
\end{proof}

\begin{lemma}[Prefix and suffix]\label{lem:prefix-suffix}
Let $n\ge3$, let $b$ be a common lower bound for
$C_{\mathtt{0NN}}(n-1,0,1)$ and
$C_{\mathtt{0NN}}(n-1,0,2)$, and let
$S=(s_0,\ldots,s_\ell)$ be a legal sequence, of an unconstrained 
instance or of an instance with constrained pegs, in which
$d_n$ moves at least once.

\begin{enumerate}
\item[(i)]
If $s_0$ is a tower of all $n$ disks in color $0$, then
the part of $S$ before the first move of $d_n$ has at
least $b$ moves.
\item[(ii)]
If $s_\ell$ is a tower of all $n$ disks on one peg with
common color $c'\in\mathbb Z_3$, then
the part of $S$ after the last move of $d_n$ has at
least $b$ moves.
\end{enumerate}
\end{lemma}

\begin{proof}
Notice that removing prescribed peg constraints can only
decrease the minimum number of moves. Therefore, any lower
bound valid after removing these constraints also applies
to the original instance. 

(i)
By Lemmas~\ref{lem:rec} and~\ref{lem:induced-peg-color},
the prefix transfers the tower of the $n-1$ smaller disks
from a peg effectively constrained to color $0$ to another
peg. Claim~\ref{clm:prefix-obstruction} excludes final
color $0$. After discarding the prescribed peg constraints
and relabeling the pegs as in the proof of
Lemma~\ref{lem:CCeq1}, the prefix is therefore a legal
solution of an $(n-1,\mathtt{0NN},0,1)$ or an
$(n-1,\mathtt{0NN},0,2)$ instance, so its length is at
least $b$.

(ii)
Discard the prescribed peg constraints, reverse the
sequence, and replace every disk color $a$ by
$c'-a$ modulo $3$.
Denote the transformed sequence by
$S'=(s'_0,\ldots,s'_\ell)$: the disk positions in $s'_i$
are those in $s_{\ell-i}$, with colors replaced as
specified. The initial state of $S'$ is a tower in
color $c'-c'=0$.

To verify legality, consider an original move
$s_{k-1}\to s_k$ from $p$ to $q$, changing a disk's
color from $a$ to $a+1$.
The corresponding transition
$s'_{\ell-k}\to s'_{\ell-k+1}$ moves that disk from
$q$ to $p$ and changes its color from
$c'-a-1$ to
$c'-a$, an increment of one modulo $3$.
The disk is topmost on $q$ in $s_k$.
If $p$ still contains a disk after the original move,
its topmost disk in $s_k$ is larger and has color $a$,
since it lay directly below the moved disk in $s_{k-1}$.
Its transformed color is $c'-a$,
as required for the reverse placement.
If $p$ is empty in $s_k$, the reverse placement is legal
because the peg constraints have been discarded.
Thus $S'$ is a legal unconstrained  sequence.
The part of $S$ after the last move of $d_n$ becomes
the part of $S'$ before the first move of $d_n$,
to which (i) applies.
\end{proof}

\begin{proposition}\label{prop:aux-lower-bounds}
\begingroup
\setlength{\abovedisplayskip}{4pt}
\setlength{\belowdisplayskip}{4pt}
\setlength{\abovedisplayshortskip}{2pt}
\setlength{\belowdisplayshortskip}{4pt}
\noindent
(a) For $n\ge2$,
\[
C_{\mathtt{N21}}(n,0,1)\ge\frac{x_{n+1}}2,\quad
C_{\mathtt{N12}}(n,0,2)\ge\frac{x_{n+1}}2+1.
\]
\noindent
(b) Let $n\ge3$, and let $b$ be a common lower bound for
$C_{\mathtt{0NN}}(n-1,0,1)$ and
$C_{\mathtt{0NN}}(n-1,0,2)$. Then
\[
C_{\mathtt{N21}}(n,0,1)\ge\frac{x_{n+1}}2+b,\quad
C_{\mathtt{N12}}(n,0,2)\ge\frac{x_{n+1}}2+1+b.
\]
\endgroup
\end{proposition}

\begin{proof}
Let $S=(s_0,\ldots,s_m)$ solve either instance, and let $s_t$
be the state immediately before the first move of $d_n$.
This move changes its color from $0$ to $1$, so its destination
must be the peg constrained to color $1$.
By Lemma~\ref{lem:rec}, the smaller tower is therefore on the
peg constrained to color $2$, and all its disks have color $2$.
Throughout the prefix, $d_n$ remains on the source peg in color $0$,
inducing its color constraint by Lemma~\ref{lem:induced-peg-color}.
In source--auxiliary--target order, the smaller-disk instance
thus has pattern $\mathtt{012}$ and endpoint colors $0,2$.
Using the peg relabeling described in the proof of
Lemma~\ref{lem:CCeq1}, Theorems~\ref{theo:Cyclic}
and~\ref{thm:cycle_3peg_A_C}, and the definition of $x_n$,
we obtain
\[
t\ge C_{\mathtt{012}}(n-1,0,2)
=\CP(n-1,p_1,p_3)
=\frac{x_{n+1}}2-1.
\]

The disk $d_n$ moves at least once for final color $1$ and at least
twice for final color $2$, since its number of moves is congruent
to its final color modulo $3$. Adding these moves proves (a).
For (b), let $n\ge3$. The final state is a tower of all $n$ disks
in a common color, so by Lemma~\ref{lem:prefix-suffix}(ii) at least
$b$ moves follow the last move of $d_n$. These moves are disjoint
from the prefix and from the moves of $d_n$; adding them to the estimates
in (a) proves (b).
\end{proof}


\begin{lemma}\label{lem:quantitative-auxiliary}
For $m\ge2$, 
\[
C_{\mathtt{0NN}}(m,0,1)\ge\frac{x_{m+1}}2+2,
\qquad
C_{\mathtt{0NN}}(m,0,2)\ge\frac{x_{m+1}+x_m}{2}+2.
\]
\end{lemma}

\begin{proof}
We first verify the initial bounds for $m=2$.
For $(2,\mathtt{0NN},0,1)$, the ordinary three-peg
ToH lower bound gives at least $2^2-1=3$ moves,
and the total number of moves is congruent to $2$ modulo $3$.
Thus $C_{\mathtt{0NN}}(2,0,1)\ge5$.
For $(2,\mathtt{0NN},0,2)$, each disk moves at least twice,
and the total number of moves is congruent to $1$ modulo $3$.
A four-move solution would therefore move each disk exactly twice.
If $d_2$ moves immediately after the first move of $d_1$,
both disks have color $1$ on the two free pegs, and neither
can move: its next color would be $2$, which the constrained
source peg does not accept, and the other free peg either
has a smaller disk or has color $1$.
Thus $d_1$ must make both its moves before the first move of $d_2$.
But then $d_1$ cannot move again, and $d_2$ cannot reach the
peg occupied by $d_1$. Hence four moves do not suffice, and
$C_{\mathtt{0NN}}(2,0,2)\ge7$.
Lemma~\ref{theo:solution} supplies algorithms of costs $5$ and $7$,
respectively, so both two-disk bounds are exact.

Let $m\ge3$, and consider any solution of either
$(m,\mathtt{0NN},0,1)$ or $(m,\mathtt{0NN},0,2)$.
Let $s_t$ be the state immediately before the first move of $d_m$.
In $s_t$, the smaller disks form a tower on $p_2$ or $p_3$,
by Lemma~\ref{lem:rec}. 
Claim~\ref{clm:prefix-obstruction} excludes color $0$.
If the smaller tower has color $1$,
the first move of $d_m$ places it on the other free peg
in color $1$.
No legal move is then possible: moving $d_1$ would give it
color $2$, which is accepted neither by the color-$0$ constraint of
peg $p_1$ nor by $d_m$; moving $d_m$ would also give it
color $2$, so it cannot return to $p_1$, and it cannot move
onto the smaller tower. Thus the smaller tower must have
color $2$.

The initial segment is therefore a legal solution of an
$(m-1,\mathtt{0NN},0,2)$ instance, after relabeling the
two free pegs as described in the proof of
Lemma~\ref{lem:CCeq1}. Hence its length is at least
$C_{\mathtt{0NN}}(m-1,0,2)$.

In the state $s_{t+1}$ immediately after its first move,
$d_m$ has color $1$ and lies on the other free peg. If it moves again, its second move gives it
color $2$, so it cannot return to the fixed color-$0$ peg
$p_1$. It must move to the peg occupied by the smaller tower
immediately after its first move. Let $s_{t''}$ be the state immediately before this second move.
In $s_{t''}$, the smaller tower must therefore be on $p_1$ in color $0$,
by Lemma~\ref{lem:rec} and Observation~\ref{obs:invariant}.
Throughout the intervening segment from $s_{t+1}$ to $s_{t''}$,
$d_m$ remains fixed in color $1$. By Lemma~\ref{lem:induced-peg-color}, the induced instance has role pattern
$\mathtt{N10}$ and endpoint colors $2,0$. By
Lemmas~\ref{lem:CCeq1} and~\ref{lem:pegsCCeq2}, its length
is at least
\[
 C_{\mathtt{N10}}(m-1,2,0)
 =C_{\mathtt{N21}}(m-1,0,1).
\]
This intervening segment is shown in
Figure~\ref{fig:aux-before-second}, with the two unconstrained
pegs relabeled if necessary.

\par\medskip
\noindent
\begin{minipage}{\linewidth}
\centering
\includegraphics[width=0.75\linewidth]{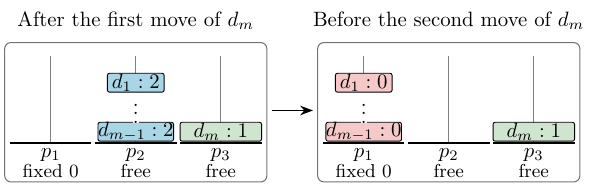}
\captionsetup{font=footnotesize}
\captionof{figure}{The segment between the first
and second moves of $d_m$. The smaller tower moves
from $p_2$ in color $2$ to $p_1$ in color $0$, while
$d_m$ remains fixed on $p_3$ in color $1$.
The two unconstrained pegs are relabeled if necessary.}
\label{fig:aux-before-second}
\end{minipage}
\par\medskip

For the instance $(m,\mathtt{0NN},0,1)$, if $d_m$ never
moves again after its first move, it must already be on the
target peg $p_3$. The smaller tower is then on $p_2$ in
color $2$ in $s_{t+1}$. In this case, let $s_{t''}$ denote
the final state of the solution. By Lemma~\ref{lem:induced-peg-color},
the remaining segment from $s_{t+1}$ to $s_{t''}$ solves a smaller-disk instance with role
pattern $\mathtt{N01}$ and endpoint colors $2,1$.
This remaining segment is shown in
Figure~\ref{fig:aux-final}.
By Lemmas~\ref{lem:CCeq1} and~\ref{lem:pegsCCeq2}, its
length is at least
\[
 C_{\mathtt{N01}}(m-1,2,1)
=C_{\mathtt{N12}}(m-1,0,2).
\]

\begin{figure}[!htbp]
\centering
\includegraphics[width=0.75\linewidth]{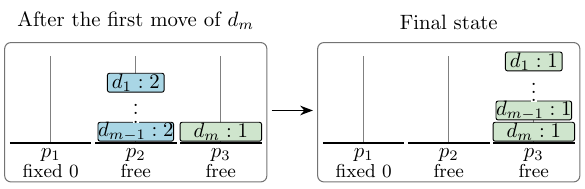}
\captionsetup{font=footnotesize}
\caption{Completion of the solution
when $d_m$ moves exactly once. The smaller tower moves
from $p_2$ in color $2$ to $p_3$ in color $1$, while
$d_m$ remains fixed on $p_3$ in color $1$.}
\label{fig:aux-final}
\end{figure}

We now prove the two stated bounds simultaneously by induction on $m$,
using the segments just identified. If $d_m$ moves exactly once,
the entire suffix is the $\mathtt{N01}$ instance described above.
If it moves more than once, we count separately the initial segment,
the segment between its first and second moves, all moves of $d_m$,
and the suffix after its last move. These groups of moves are disjoint;
any other moves may be omitted from the lower bound.

For $m=2$, the exact costs $5$ and $7$ proved above satisfy the
claimed bounds, whose right-hand sides are $x_3/2+2=5$ and
$(x_3+x_2)/2+2=6$.
For $m=3$, the initial segment has at least $7$ moves.
Proposition~\ref{prop:aux-lower-bounds} gives
$C_{\mathtt{N21}}(2,0,1)\ge3$ and
$C_{\mathtt{N12}}(2,0,2)\ge4$, while the suffix after the last
move of $d_3$ has at least $5$ moves, by Lemma~\ref{lem:prefix-suffix}(ii)
and the two-disk bounds.
For final color $1$, the disk $d_3$ moves either once or at least
four times. In the first case the total is at least $7+1+4=12$;
in the second it is at least $7+3+4+5=19$.
For final color $2$, it moves at least twice, giving at least
$7+3+2+5=17$ moves.
Since $x_4=16$, these estimates imply the required bounds
$C_{\mathtt{0NN}}(3,0,1)\ge x_4/2+2=10$ and
$C_{\mathtt{0NN}}(3,0,2)\ge(x_4+x_3)/2+2=13$.

Let $m\ge4$ and assume both assertions for all smaller numbers
of disks down to $2$. At $m-2$, both costs are at least
$x_{m-1}/2+2$. Applying
Proposition~\ref{prop:aux-lower-bounds}(b) with $n=m-1\ge3$ and
$b=x_{m-1}/2+2$ therefore gives
\[
C_{\mathtt{N21}}(m-1,0,1)\ge\frac{x_m+x_{m-1}}2+2,
\quad
C_{\mathtt{N12}}(m-1,0,2)\ge\frac{x_m+x_{m-1}}2+3.
\]
At $m-1$, both auxiliary costs are at least $x_m/2+2$.
Thus the suffix after the last move of $d_m$ contains at least
$x_m/2+2$ moves, by Lemma~\ref{lem:prefix-suffix}(ii).

Consider first final color $1$. If $d_m$ moves exactly once, its move and the remaining
smaller-disk segment together require at least
$1+C_{\mathtt{N12}}(m-1,0,2)\ge(x_m+x_{m-1})/2+4$
moves.
If $d_m$ moves again, it moves at least four times. The intervening
segment, these four moves, and the suffix then contribute at least
$C_{\mathtt{N21}}(m-1,0,1)+4+x_m/2+2$, which is also at least
$(x_m+x_{m-1})/2+4$.
Hence in either case the induction hypothesis gives
\[
\begin{aligned}
C_{\mathtt{0NN}}(m,0,1)
&\ge C_{\mathtt{0NN}}(m-1,0,2)+\frac{x_m+x_{m-1}}2+4\\
&\ge\frac{x_m+x_{m-1}}2+2+\frac{x_m+x_{m-1}}2+4
=\frac{x_{m+1}}2+6.
\end{aligned}
\]
Here the last equality uses $x_{m+1}=2x_m+2x_{m-1}$.
For final color $2$, the disk $d_m$ moves at least twice.
Counting the initial segment, the segment between its first two
moves, those two moves, and the suffix after its last move gives
\[
\begin{aligned}
C_{\mathtt{0NN}}(m,0,2)
&\ge C_{\mathtt{0NN}}(m-1,0,2)
+C_{\mathtt{N21}}(m-1,0,1)+2+\frac{x_m}{2}+2\\
&\ge\frac{x_m+x_{m-1}}2+2+\frac{x_m+x_{m-1}}2+2
+2+\frac{x_m}{2}+2\\
&=\frac{x_{m+1}+x_m}{2}+8.
\end{aligned}
\]
These inequalities imply the two asserted bounds and complete
the simultaneous induction.
\end{proof}

\begin{theorem}[Prefix--suffix lower bounds]\label{thm:prefix-suffix}
For $n\ge3$,
\[
C_{\mathtt{NNN}}(n,0,0)\ge x_n+7,\quad
C_{\mathtt{NNN}}(n,0,1)\ge x_n+5,\quad
C_{\mathtt{NNN}}(n,0,2)\ge x_n+6.
\]
For $n=3$, 
$
C_{\mathtt{NNN}}(3,0,0)\ge15$,
$C_{\mathtt{NNN}}(3,0,1)\ge13$,
$C_{\mathtt{NNN}}(3,0,2)\ge14$.
\end{theorem}

\begin{proof}
Let $n\ge3$, let $j\in\{0,1,2\}$, and let
$S=(s_0,\ldots,s_\ell)$ be any solution of $(n,\mathtt{NNN},0,j)$
between distinct source and target pegs.
Let $u$ and $v$ be the indices of the first and last moves of $d_n$;
these moves are $s_{u-1}\to s_u$ and $s_{v-1}\to s_v$.
By Lemma~\ref{lem:quantitative-auxiliary}, both
$C_{\mathtt{0NN}}(n-1,0,1)$ and $C_{\mathtt{0NN}}(n-1,0,2)$ are at least
$x_n/2+2$. Lemma~\ref{lem:prefix-suffix}(i) and~(ii) with $b=x_n/2+2$ therefore give
\[
u-1\ge\frac{x_n}{2}+2,\qquad
\ell-v\ge\frac{x_n}{2}+2.
\]
The middle segment contains every move of $d_n$. The number of
moves of $d_n$ is congruent to $j$ modulo $3$, so
$v-u+1\ge j$ for $j\in\{1,2\}$.
For $j=0$, it must move because the source and target pegs are distinct;
thus $v-u+1\ge3$.
These three segments contain every move exactly once. Consequently,
\[
\ell=(u-1)+(v-u+1)+(\ell-v)
\ge\begin{cases}
2(x_n/2+2)+3=x_n+7,&j=0,\\
2(x_n/2+2)+j=x_n+4+j,&j\in\{1,2\}.
\end{cases}
\]
Since $S$ was arbitrary, the three asserted bounds follow.

We retain the stronger estimates for $n=3$ as follows.
By Lemmas~\ref{lem:rec} and~\ref{lem:induced-peg-color}
and Claim~\ref{clm:prefix-obstruction}, the prefix before
the first move of $d_3$ solves a two-disk $\mathtt{0NN}$
instance with initial color $0$ and final color $1$ or $2$,
after peg relabeling by Lemma~\ref{lem:CCeq1}.
The two-disk bounds proved in
Lemma~\ref{lem:quantitative-auxiliary} give at least
$5$ moves in this prefix, and at least $7$ if its final
color is $2$. By Lemma~\ref{lem:prefix-suffix}(ii), the suffix
after the last move of $d_3$ also contains at least $5$ moves.

For final color $0$, $d_3$ moves at least three times,
so the total is at least $5+3+5=13$.
Each disk moves a multiple of three times; hence the total
is divisible by three and is at least $15$.

For final color $1$, if $d_3$ moves at least four times,
the total is at least $5+4+5=14\ge13$.
Otherwise it moves exactly once. The smaller tower cannot
have color $1$ immediately before that move: afterward,
it and the fixed disk $d_3$ would both have color $1$,
so Lemma~\ref{lem:dif-colors} would prevent completion.
Its color is therefore $2$, and the total is at least
$7+1+5=13$.

For final color $2$, if $d_3$ moves at least five times,
the total is at least $5+5+5=15\ge14$.
Otherwise it moves exactly twice, from the source peg
to the third peg and then to the target peg.
By Lemma~\ref{lem:rec}, both smaller disks are on the
target peg before the first move and on the source peg
before the second. Each therefore moves at least once
between these moves of $d_3$, giving at least
$5+2+2+5=14$ moves in total.
This proves all three bounds for $n=3$.

\end{proof}

\begin{proof}[Proof of Theorem~\ref{thm:explicit-lower-bounds}]
Theorem~\ref{thm:prefix-suffix} gives all three bounds for initial
color $0$. Lemma~\ref{lem:pegsCCeq2} extends them to every
initial color $c\in\mathbb Z_3$.
\end{proof}

The explicit lower bounds can now be combined with the algorithmic upper bounds of Section~\ref{sec:ub} to obtain the following result and its asymptotic consequences.

\begin{theorem}[Main result]\label{cor:approximation-guarantee}
For $n\ge3$,
\begin{align*}
x_n+7&\le C_{\mathtt{NNN}}(n,0,0)\le A_{\mathtt{NNN}}(n,0,0)
=2x_n+x_{n-1}+1,\\
x_n+5&\le C_{\mathtt{NNN}}(n,0,1)\le A_{\mathtt{NNN}}(n,0,1)
=x_{n+1}-1,\\
x_n+6&\le C_{\mathtt{NNN}}(n,0,2)\le A_{\mathtt{NNN}}(n,0,2)
=2x_n+3.
\end{align*}
For $n=3$, $C_{\mathtt{NNN}}(n,0,0)\ge15$, $C_{\mathtt{NNN}}(n,0,1)\ge13$, and $C_{\mathtt{NNN}}(n,0,2)\ge14$.
Consequently,
\[
\begin{aligned}
&\limsup_{n\to\infty}\frac{A_{\mathtt{NNN}}(n,0,0)}{C_{\mathtt{NNN}}(n,0,0)}
\le\frac{3+\sqrt3}{2},\qquad
\limsup_{n\to\infty}\frac{A_{\mathtt{NNN}}(n,0,1)}{C_{\mathtt{NNN}}(n,0,1)}
\le1+\sqrt3,\\
&\limsup_{n\to\infty}\frac{A_{\mathtt{NNN}}(n,0,2)}{C_{\mathtt{NNN}}(n,0,2)}\le2.
\end{aligned}
\]
The same conclusions hold after adding any $c\in\mathbb Z_3$ to both endpoint colors.
\end{theorem}
\begin{proof}
Combine Theorem~\ref{thm:explicit-lower-bounds} with the exact
algorithmic costs in Corollary~\ref{cor:ub}.
Since each algorithm is a legal solution, its cost is at least
the optimum. This proves the stated upper and lower bounds.
For the limits, divide each numerator and denominator by $x_n$.
The exact formula for $x_k$ gives
$x_{n-1}/x_n\to1/(1+\sqrt3)$,
$x_{n+1}/x_n\to1+\sqrt3$, and $1/x_n\to0$.
Consequently,
\[
\begin{aligned}
&\lim_{n\to\infty}\frac{2x_n+x_{n-1}+1}{x_n+7}
=2+\frac1{1+\sqrt3}=\frac{3+\sqrt3}{2},\\
&\lim_{n\to\infty}\frac{x_{n+1}-1}{x_n+5}=1+\sqrt3,
\qquad
\lim_{n\to\infty}\frac{2x_n+3}{x_n+6}=2.
\end{aligned}
\]

Since each algorithm-to-optimum ratio is at most the corresponding
algorithmic cost divided by the stated positive lower bound, these limits
give the claimed bounds on the limit superior.
Lemma~\ref{lem:pegsCCeq2}, together with the corresponding color
normalization of the algorithms, proves the assertions for arbitrary
initial color.
\end{proof}

\begin{corollary}[Asymptotic complexity]\label{cor:unrestricted-asymptotics}
For every $c\in\mathbb Z_3$ and $j\in\{0,1,2\}$,
\[
 C_{\mathtt{NNN}}(n,c,c+j)=\Theta((1+\sqrt3)^n).
\]
\end{corollary}
\begin{proof}
Since $x_n=\Theta((1+\sqrt3)^n)$, the lower and upper
bounds in Theorem~\ref{cor:approximation-guarantee}
are both of order $\Theta((1+\sqrt3)^n)$.
The result follows.
\end{proof}

\section{Summary and Future Work}\label{sec:conclusion}

We introduced a three-color generalization of the Magnetic
Tower of Hanoi and established explicit upper and lower bounds
for unconstrained instances with initial color $0$ and each
final color $j\in\{0,1,2\}$, between distinct source and target
pegs. 
The recursive algorithms use auxiliary instances with fixed
peg colors, and we determine their exact move counts.
The lower bounds follow by identifying segments of every
legal solution that solve smaller-disk instances, including
the segments before the first and after the last move of
the largest disk.

Our explicit bounds imply that the optimal number of moves is
$\Theta((1+\sqrt3)^n)$ and asymptotic approximation guarantees
of $(3+\sqrt3)/2$, $1+\sqrt3$, and $2$ for final colors
$0$, $1$, and $2$, respectively.
For final color $2$, the algorithm also uses asymptotically
a fraction $4-2\sqrt3$ of the optimal number of moves
for the corresponding fully constrained instance.

A breadth-first search verifies that the recursive algorithms
are optimal for $1\le n\le11$
and every final color $j\in\{0,1,2\}$,
starting from color $0$. These computations support the
conjecture
\[
C_{\mathtt{NNN}}(n,0,j)=A_{\mathtt{NNN}}(n,0,j)
\qquad(n\ge1,\ j\in\{0,1,2\}).
\]
Proving this conjecture remains the main
open problem. The exact algorithmic costs establish upper
bounds, but a proof of optimality requires sharper structural
constraints on arbitrary legal solutions.

Further directions include extending the
model to $q$ colors and $r$ pegs, particularly four colors
and four pegs. Such extensions require identifying suitable
auxiliary instances and determining how the numbers of colors
and pegs affect solvability and the minimum number of moves.
One may also consider more general rules for changing disk
colors, sets of permitted colors on each peg, or restrictions
on moves between pegs.


\end{document}